\documentclass[11pt,a4paper]{article}
\usepackage[T1]{fontenc}
\usepackage{lmodern}
\usepackage[margin=29mm,top=25mm,bottom=26mm]{geometry}
\usepackage{amsmath,amssymb,amsthm,mathtools,microtype}
\usepackage{xcolor}
\definecolor{linkblue}{RGB}{24,62,90}
\usepackage[colorlinks=true,allcolors=linkblue,bookmarksnumbered=true]{hyperref}
\hypersetup{pdftitle={Legendre duality and a sharp symmetrised transport inequality for continuous martingales},
 pdfauthor={Rama Cont},pdfsubject={Bicausal transport, specific relative entropy and martingale bridges}}
\numberwithin{equation}{section}
\newtheorem{theorem}{Theorem}[section]

\newtheorem{proposition}[theorem]{Proposition}
\newtheorem{lemma}[theorem]{Lemma}
\newtheorem{corollary}[theorem]{Corollary}
\theoremstyle{remark}
\newtheorem{remark}[theorem]{Remark}
\DeclareMathOperator{\tr}{tr}
\DeclareMathOperator{\Law}{Law}
\newcommand{\R}{\mathbb R}
\newcommand{\E}{\mathbb E}
\newcommand{\W}{\mathbb{W}}
\newcommand{\M}{\mathcal M_d^2}
\newcommand{\F}{\mathcal F}
\newcommand{\AW}{\mathcal{AW}_{2,\mathrm{qv}}}
\newcommand{\Id}{I_d}
\newcommand{\Spp}{\mathbb S_{++}^d}
\newcommand{\wt}{\widetilde}
\newcommand{\dd}{\mathop{}\!\mathrm{d}}
\newcommand{\dif}{\mathrm d}
\newcommand{\hn}{\underline h}
\newcommand{\Jmin}{\mathcal J}
\newcommand{\hmin}{\mathcal H}
\newcommand{\BassLaw}[1]{P^{\mathrm B}_{#1}}
\newcommand{\smalltitle}[1]{\smallskip\noindent\textit{#1.}\ }
\title{\vspace*{-11mm}\bfseries Legendre duality and a sharp\\
symmetrised transport inequality\\
for continuous martingales}
\author{Rama Cont\\Mathematical Institute, University of Oxford}
\date{December 2026}

\begin{document}
\maketitle
\begin{abstract}
For laws $P,Q$ of continuous $\mathbb R^d$-valued square-integrable martingales starting at
zero, we prove a path-space version
of Fathi's symmetrised Talagrand inequality:
$$\mathcal{AW}_{2,qv}(P,Q)^2\le 2J_I(P)+2J_I(Q).$$ Here $\mathcal{AW}_{2,qv}$
is the adapted Wasserstein distance with quadratic variation cost and
$J_I$ is the action functional
$2J_I(P)=E^P\big[|X_1|^2-d-\int_0^1\log\det a_t\,dt\big]$, where $a_t$
is the density of the absolutely continuous part of the quadratic
covariation of $X\sim P$. The constant~$2$ is optimal in every
dimension. Equality is attained by some pairs of martingales with
distinct non-Gaussian terminal laws, whereas equality in Fathi's
inequality forces Gaussian laws.  Since the action $J_I$ is bounded above by the specific  entropy with respect to Wiener measure,  this 
extends F\"ollmer's transport inequality to pairs of martingales in any dimension.

Minimising over martingales with prescribed terminal laws leads to a refinement of Fathi's inequality which, 
for centred laws of finite Gaussian relative entropy, is strict whenever either law is non-Gaussian. Yet the refined inequality admits non-Gaussian extremisers.
We construct such extremisers through a Legendre duality between least-action martingale bridges which inverts their quadratic covariation rates.

In the dual formulation of the transport inequality, every
bounded lower semicontinuous function attains equality after
the addition of a suitable linear function. This duality leads to a decomposition of the gap in
the functional Blaschke--Santal\'o inequality into three
nonnegative terms.
Finally,  we show that the least action equals the least specific entropy for every centred terminal law of finite Gaussian relative entropy.
\end{abstract}
\par\smallskip
{\small\raggedright\noindent\textit{Keywords}\quad Transport inequalities, entropy, symmetrised Talagrand inequality,  adapted Wasserstein distance, continuous martingales, parabolic Monge-Amp\`ere equation,
Legendre duality, causal transport, 
specific relative entropy, \mbox{functional Blaschke--Santal\'o inequality}.\par
\par}

\setcounter{tocdepth}{1}
\tableofcontents

\clearpage
\section{Introduction}\label{sec:introduction}

For the standard Gaussian measure $\gamma_d=N(0,\Id)$, Maurey's
property~$(\tau)$~\cite{Mau91} asserts that for every bounded
Borel function $f\colon\R^d\to\R$,
\[
 \left(\int e^{Qf}\dd\gamma_d\right)
 \left(\int e^{-f}\dd\gamma_d\right)\le 1,
 \qquad Qf(x)=\inf_{y\in\R^d}\left\{f(y)+\tfrac14|x-y|^2\right\}.
\]
By \cite[Proposition~8.2]{GL10}, this is equivalent to the
symmetric transport inequality
\[
 W_2(\mu,\nu)^2\le 4H(\mu\mid\gamma_d)+4H(\nu\mid\gamma_d),
 \qquad \mu,\nu\in\mathcal P_2(\R^d),
\]
where $H$ denotes relative entropy. Opposite translates of $\gamma_d$
attain equality. When at least one of the two laws is centred,
Fathi~\cite[Theorem~1.1]{Fathi2018} obtained the sharp bound
\[
 W_2(\mu,\nu)^2\le 2H(\mu\mid\gamma_d)+2H(\nu\mid\gamma_d).
\]
Among centred laws of finite relative entropy, equality characterises
Gaussian pairs with inverse covariance matrices \cite{Fathi2018}.  Courtade, Fathi and
Mikulincer~\cite{CourtadeFathiMikulincer2024} gave a stochastic proof
using time reversal of martingale representations.

Like Talagrand's
inequality \cite[Section~3]{FoellmerCouplings}, Fathi's dimension-independent
inequality leads to an analogous inequality  on Wiener space with $\gamma_d$ replaced by the Wiener measure $\mathbb{W}_d$ and the Cameron--Martin norm as cost. However this  inequality
yields trivial bounds when applied to martingale laws: a martingale law  absolutely continuous with
respect to $\mathbb W_d$ is $\mathbb W_d$ itself, so the 
inequality gives no information about other martingale laws.
This raises the question whether such a transport
inequality can be established for martingale laws, including
mutually singular ones, by replacing relative entropy and the
Cameron--Martin cost with finite-valued quantities.

We establish a counterpart of Fathi's inequality on path space, applicable to  martingale laws  in any dimension, including laws singular with respect to the Wiener measure. For laws
$P,Q$ of continuous $\mathbb R^d$-valued square-integrable martingales starting at zero, we prove
$$\mathcal{AW}_{2,qv}(P,Q)^2\le 2J_I(P)+2J_I(Q).$$ Here $\mathcal{AW}_{2,qv}$ is the
adapted Wasserstein distance with quadratic (co)variation cost and $J_I$ is an action functional expressed in terms of  the quadratic covariation $[X]$ of  $X$:
\begin{equation}\label{eq:J1}
 2J_I(P)=\E^P\left[\|X_1\|^2-d-\int_0^1\log\det a_t\,\dd t\right],
 \qquad X\sim P\quad     
\end{equation}
where $a_t=d[X]^{\rm ac}/dt$ is the density of the absolutely continuous part of $[X]$.
The constant~$2$ is optimal in
every dimension. 
In Fathi's inequality, equality holds only for Gaussian
measures; here, equality is attained by some pairs of martingales with
 non-Gaussian terminal laws. 

The action $J_I$ is a lower bound for the {\it specific relative entropy}
$h(P\,|\,\mathbb W_d)$, the lower limit of the relative entropy per
observation along dyadic grids \cite{GantertThesis,Gantert1994}:
$J_I(P)\le h(P\,|\,\mathbb W_d)$.
Combined with the above result, this gives a sharp symmetrised
extension of F\"ollmer's transport inequality for a scalar martingale
and Brownian motion \cite[Theorem~32]{FoellmerCouplings} to 
martingale laws in any dimension:
\[
 \mathcal{AW}_{2,qv}(P,Q)^2\le 2h(P\,|\,\mathbb W_d)+2h(Q\,|\,\mathbb W_d).
\]
Minimising the action $J_I$  over martingales with prescribed terminal laws leads to a refinement of Fathi's inequality which, 
for centred laws of finite Gaussian relative entropy,  is strict whenever either law is non-Gaussian. Yet the refined inequality admits non-Gaussian extremisers.

A central role in our analysis is played by Legendre duality between least-action martingale bridges (Theorem~\ref{thm:legendre}). 
 We show that this duality extends to the value operator of the
associated stochastic control problem. This yields a large class of
extremisers for a martingale analogue of Maurey's property~$(\tau)$,
and an exact decomposition of the gap in the functional
Blaschke--Santal\'o inequality.

\subsection{Main results}
We now describe the results in more detail.

\paragraph{A sharp symmetrised transport inequality on path space.}
Our first result (Theorem~\ref{thm:sharp}) establishes a path-space
counterpart of Fathi's symmetrised Talagrand inequality for continuous
martingales in arbitrary dimension. For laws $P,Q$ of continuous square-integrable martingales on $[0,1]$ starting at zero in $\mathbb R^d$, we show that
$$ W_2(P_1,Q_1)^2
 \le \AW(P,Q)^2
 \le 2J_I(P)+2J_I(Q). $$
Here $\AW$ is the adapted Wasserstein distance associated with
the quadratic variation cost, $P_1,Q_1$ are the terminal laws,
and $J_I$ is the functional defined by \eqref{eq:J1}.
No absolute continuity assumption on $[X]$
is required.
The constant~$2$ is optimal in every dimension. 

Whereas equality
in Fathi's inequality at finite relative entropy characterises
Gaussian pairs with inverse covariance matrices, we exhibit
pairs of martingales with distinct non-Gaussian terminal laws
attaining equality simultaneously in both inequalities.
The proof is based on a  bicausal coupling \cite{ContLim} of the martingales (Lemma \ref{lem:coupling}).
\paragraph{A sharp symmetrised extension of F\"ollmer's inequality.}
Lemma~\ref{lem:entropy} shows that
\[
 J_I(P)\le \hn(P\mid\mathbb W_d)
\]
in arbitrary dimension, including when the quadratic
covariation has a singular component.  This extends previous results of  \cite[Theorem~17]{FoellmerCouplings} ($d=1$) and
\cite[Theorem~2.4]{BackhoffBellotto} (absolutely continuous
covariation).
Combining this
estimate with~(2.4) yields a sharp symmetrised extension
of F\"ollmer's transport inequality
\cite[Prop.~29 and Thm.~32]{FoellmerCouplings} to  arbitrary martingale laws $P,Q$ in any
dimension:
\[
 \AW(P,Q)^2
 \le 2\hn(P\mid\W_d)+2\hn(Q\mid\W_d)
\]
The constant~$2$ is optimal in every dimension.
\paragraph{A strict refinement of Fathi's inequality.}
Minimising the bound in Theorem~\ref{thm:sharp} over martingales
with prescribed centred terminal laws $\mu,\nu$ yields
\[
 W_2(\mu,\nu)^2
 \le 2\Jmin(\mu)+2\Jmin(\nu)
 \le 2H(\mu\mid\gamma_d)+2H(\nu\mid\gamma_d),
\]
where $\Jmin(\mu)$ denotes the least action among martingales
with terminal law $\mu$. When both relative entropies are finite,
the second inequality is strict when either law is
non-Gaussian (Corollary~\ref{cor:fathi}). Nevertheless, the
first inequality admits non-Gaussian extremisers.

\paragraph{Legendre duality and non-Gaussian extremisers.}
For quadratic forms, the Legendre transform corresponds to matrix
inversion. We show that this correspondence extends to a duality
between optimal martingale bridges, providing a systematic way of
constructing non-Gaussian extremisers of sharp transport inequalities. 
We show that the invariance of  the parabolic Monge--Amp\`ere equation
\[
 \partial_t w=-\tfrac12\log\det D_x^2w
\]
 under the  Legendre transform in the spatial
variable induces a duality between
least-action martingale bridges (Theorem~\ref{thm:legendre}).
Under regularity and ellipticity assumptions, if $X$ is a
martingale with quadratic covariation rate
$a_t=(D_x^2w(t,X_t))^{-1}$, then
\[
 Y_t=\nabla w(t,X_t)
\]
is a martingale with quadratic covariation rate $a_t^{-1}$.
Both martingales minimise the action for their respective
endpoints (Corollary~\ref{cor:duals}).
 We establish a converse under
regularity assumptions (Proposition~\ref{prop:converse}).
We provide explicit non-Gaussian examples including uniformly elliptic
diffusions with periodic coefficients and reflected, centred
lognormal martingales.

\paragraph{Functional inequalities and convex duality.}

This symmetry extends to the value operator $S_t$ of the
dual control problem, defined as the  supremum over continuous
square-integrable martingales starting from $x$ at time $t$ of the expected value of $f(X_1)$ minus the action.
For every bounded lower semicontinuous
function $f$, we prove the commutation identity
(Theorem~\ref{thm:commutation})
\[
 S_t(f^k)=(S_t f)^k,\qquad
 f^k(y)=\inf_x\left\{\tfrac12|x-y|^2-f(x)\right\}.
\]
Consequently, every bounded lower semicontinuous even function
is an extremiser of the dual transport inequality.
More generally, every bounded lower semicontinuous function
becomes an extremiser after the addition of a suitable linear
function.

We use this identity to derive a decomposition of the
functional Blaschke--Santal\'o gap into two nonnegative
terms for even perturbations of the Gaussian potential.
Under the weaker assumption that the associated probability
measure is centred, a third nonnegative term appears
(Corollary~\ref{cor:santalo-deficit}). An explicit perturbation
of the Gaussian density shows that this additional term can
be strictly positive.

\paragraph{Least action and least specific relative entropy.}
Finally, we prove that the least action coincides with the
least specific relative entropy for every prescribed centred
terminal law of finite Gaussian relative entropy
(Theorem~\ref{thm:values}). More precisely, every finite-action
martingale with such a terminal law can be approximated by
martingales whose specific relative entropies equal their
actions and converge to the original action. In contrast to the convex lower semicontinuous
envelope characterisation of Backhoff and Kimani Bellotto
\cite{BackhoffBellotto}, our approximation
preserves the prescribed terminal law.

\subsection{Outline}

Section~\ref{sec:sharp} establishes the transport inequalities.
Section~\ref{sec:duality} develops the martingale identities underlying
Legendre duality. Section~\ref{sec:equality} treats equality and the
dual formulation. Section~\ref{sec:examples} gives explicit extremisers.
Appendix~\ref{sec:recovery} proves the approximation theorem.

\section{A sharp symmetrised Talagrand inequality for martingales}\label{sec:sharp}

\paragraph{Action and specific relative entropy.}
Let $\M$ be the laws of continuous square-integrable $\R^d$-valued
martingales on $[0,1]$ starting at zero. Write $P_t$ for the law of $X_t$
under $P$ and decompose the matrix-valued quadratic covariation measure as
\[
 \dif[X]_t=a_t\dd t+\eta(\dd t),\qquad \tr\eta\perp\dd t .
\]
Write $\Spp$ for the positive definite symmetric $d\times d$ matrices.
For $a\in\Spp$ put
$\Phi(a)=\tfrac12(\tr a-d-\log\det a)$, with $\Phi(a)=+\infty$
for singular positive semidefinite $a$. The action relative to Wiener
measure $\W_d$ (written $\mathbb{W}_1$ in dimension one) is
\begin{equation}\label{eq:action}
 J_I(P)=\E^P\left[\int_0^1\Phi(a_t)\dd t+\tfrac12\tr\eta([0,1])\right].
\end{equation}
For $P\in\M$, the martingale isometry gives the equivalent expression
\begin{equation}\label{eq:action-terminal}
 2J_I(P)=\E^P|X_1|^2-d-\E^P\int_0^1\log\det a_t\dd t .
\end{equation}
The positive part of $\log\det a_t$ is bounded by $\tr a_t$.
Let $P^{[n]}$ denote the law of $(X_{i/n})_{i=0}^n$. Following
Gantert~\cite{GantertThesis,Gantert1994} and F\"ollmer~ \cite[Definition~18]{FoellmerDirichlet}
define
\[
 \hn(P\mid\W_d)=\liminf_{m\to\infty}2^{-m}
 H(P^{[2^m]}\mid\W_d^{[2^m]}).
\]
We write $h$ when the limit exists.

\paragraph{Bicausal couplings.}
We use completed right-continuous natural filtrations. A coupling $\pi$
of $P,Q$ is bicausal if both marginal filtrations are immersed in the joint
filtration \cite{ContLim,Lassalle}. Thus conditioning a bounded functional of $X$ on the joint
past gives the same result as conditioning it on the past of $X$, and
likewise for $Y$. In particular both processes remain martingales.
The adapted Wasserstein distance with quadratic variation cost
\cite{BBBE} satisfies
\begin{equation}\label{eq:distance}
 \AW(P,Q)^2
 =\inf_{\pi\in\Pi_{\mathrm{bc}}(P,Q)}\E^\pi\tr[X-Y]_1
 =\inf_{\pi\in\Pi_{\mathrm{bc}}(P,Q)}\E^\pi|X_1-Y_1|^2 ,
\end{equation}
where $\Pi_{\mathrm{bc}}(P,Q)$ denotes the bicausal couplings.
The second equality is the joint martingale isometry.
\begin{theorem}[Sharp symmetrised transport inequality]\label{thm:sharp}
For every $P,Q\in\M$,
\begin{align}
 W_2(P_1,Q_1)^2\ \le\ \AW(P,Q)^2
 &\le 2J_I(P)+2J_I(Q) \label{eq:sharp}\\
 &\le 2\hn(P\mid\W_d)+2\hn(Q\mid\W_d). \label{eq:entropy}
\end{align}
The factor $2$ is optimal in every dimension. Simultaneous equality
holds for some pairs with distinct non-Gaussian terminal laws.
\end{theorem}
For $Q=\mathbb W_1$ the entropy bound is the transport inequality of
F\"ollmer \cite[Proposition~29 and Theorem~32]{FoellmerCouplings}, also
obtained for absolutely continuous quadratic variation by Backhoff-Veraguas
and Zhang \cite[Proposition~2.16]{BackhoffZhang}. F\"ollmer extends this
one-sided bound to scalar Dirichlet processes under an additional condition
\cite[Corollary~28]{FoellmerDirichlet}; Theorem~\ref{thm:sharp} instead
compares two arbitrary martingales in any dimension.

The following coupling yields the sharp factor $2$ directly.
\begin{lemma}[Coupling through a Brownian motion]\label{lem:coupling}
Suppose $J_I(P)+J_I(Q)<\infty$. There exists a bicausal coupling
$\pi^\circ$ of $P,Q$ under which, writing $a,b$ for the respective
quadratic covariation rates,
\begin{equation}\label{eq:product}
 \E^{\pi^\circ}[X_1\cdot Y_1]
=\E^{\pi^\circ}\int_0^1\tr(a_t^{1/2}b_t^{1/2})\dd t .
\end{equation}
\end{lemma}

\begin{proof}
We first separate the singular part of $\dif[X]$ predictably.
Set $\gamma=\dd t+\tr\dif[X]$, $r=\dd t/\dd\gamma$ and
$A=\dif[X]/\dd\gamma$. Backward quotients on $((t-1/n)^+,t]$ give
predictable versions of both densities. Indeed, the cumulative functions
are continuous and adapted. In the strictly increasing time variable
$\gamma([0,t])$ they are Lipschitz, so differentiation gives the
quotient limits $\gamma$-almost everywhere. On $D=\{r>0\}$ we have
$a=A/r$ and $\mathbf1_D\dif[X]=a\dd t$. The complement carries $\eta$.
Since $a\succ0$ almost everywhere for $\dd t\otimes P$, the process
\begin{equation}\label{eq:brownian}
 W^X_t=\int_0^t\mathbf1_D a_s^{-1/2}\dd X_s
\end{equation}
has quadratic covariation $t\Id$ and is Brownian in $\F^X$.
We set the integrand to zero wherever the inverse is undefined.
Write
\[
 X_t=\int_0^t a_s^{1/2}\dd W^X_s+N^X_t,\qquad
 \dif[N^X]=\eta,\qquad [N^X,W^X]=0 .
\]
Brownian martingale representation in the filtration of $W^X$ gives
$\E[N^X_1\mid W^X]=0$, since $N^X_1$ is orthogonal to constants and
to all square-integrable stochastic integrals in that filtration.
Apply the same construction to $Y$ under $Q$.

Take the conditional laws of $X$ given $W^X=w$ and of $Y$ given
$W^Y=w$, form their product and integrate against $\W_d(\dd w)$,
as in the gluing argument of \cite[proof of Lemma~3.2]{BBBE}.
The two Brownian motions now agree almost surely. Write $W$ for their
common value. It is measurable with respect to each coordinate path,
and $X,Y$ are conditionally independent given $W$. For bounded
$V\in\F_t^Y$,
\[
 \E[V\mid X]=\E[V\mid W]=\E[V\mid\F_t^W]\in\F_t^X ,
\]
since future increments of $W$ are independent of $\F_t^Y$.
Testing against products of past observables proves immersion of
$\F^X$. Interchanging $X,Y$ gives the other immersion. Both identities
pass to the right-continuous joint filtration by reverse martingale
convergence. In particular $W$ is Brownian in that filtration.

Conditional independence and the zero conditional means give
$\E[N^X_1\cdot Y_1]=\E[X_1\cdot N^Y_1]=\E[N^X_1\cdot N^Y_1]=0$.
The isometry for the two integrals against $W$ proves \eqref{eq:product}.
\end{proof}

\paragraph{The entropy bound.}
The scalar estimate of F\"ollmer~\cite[Theorem~17, (33)]{FoellmerCouplings}
already includes the singular part of quadratic variation. In arbitrary
dimension \cite[Theorem~2.4]{BackhoffBellotto} treats absolutely continuous
quadratic covariation. We give the proof for a general matrix-valued
quadratic covariation, specialising the bound of \cite{ContBridges2026}
to Wiener measure.

\begin{lemma}[Lower bound for specific relative entropy]\label{lem:entropy}
For every $P\in\M$, including laws of infinite action,
\begin{equation}\label{eq:entropy-lower}
 \hn(P\mid\W_d)\ \ge\ J_I(P)
 =\E^P\int_0^1\Phi(a_t)\dd t+\tfrac12\E^P\tr\eta([0,1]).
\end{equation}
\end{lemma}

\begin{proof}
\smalltitle{Tests on a dyadic grid}
Fix $k>1$ and let $K_k=\{S\in\Spp:k^{-1}\Id\preceq S\preceq k\Id\}$.
First let $S$ be a step process on a dyadic grid, constant on each
interval open on the left and closed on the right, with values in $K_k$
given by Borel functions of the sampled path up to the left endpoint.
On a dyadic refinement with $n$ intervals write $S_i$ for its value on
$((i-1)/n,i/n]$ and $\Delta_i X=X_{i/n}-X_{(i-1)/n}$. Put
\[
 Z_n=\prod_{i=1}^n(\det S_i)^{1/2}
 \exp\!\left\{\tfrac n2\,\Delta_i X^\top(\Id-S_i)\Delta_i X\right\}.
\]
Under $\W_d$, conditionally on the sampled past, each factor is the
density of $N(0,S_i^{-1}/n)$ relative to $N(0,\Id/n)$ evaluated at
$\Delta_i X$. Thus $\E^{\W_d}Z_n=1$. The spectral bounds and square
integrability of $X$ give $\log Z_n\in L^1(P)$. Using
$H(P^{[n]}\mid\W_d^{[n]})\ge\E^P\log Z_n$ and the conditional
martingale isometry, we obtain
\begin{equation}\label{eq:test}
 \frac{2}{n}H(P^{[n]}\mid\W_d^{[n]})\ \ge\
 \E^P\left[\int_0^1\tr((\Id-S_t)\dif[X]_t)
                  +\int_0^1\log\det S_t\dd t\right]=:\mathcal T_P(S).
\end{equation}
The right-hand side is independent of the refinement. Hence
$2\hn(P\mid\W_d)\ge\mathcal T_P(S)$ for every such test.

\smalltitle{Approximation of predictable tests}
The predictable decomposition at the start of the proof of
Lemma~\ref{lem:coupling} uses no finiteness assumption on the action.
With its notation put
\[
 \gamma_\omega(\dd t)=\dd t+\tr\dif[X]_t(\omega),\qquad
 \rho(\dd\omega,\dd t)=P(\dd\omega)\gamma_\omega(\dd t).
\]
This measure has mass $1+\E^P|X_1|^2$. We claim that the preceding
tests are dense in $L^1(\rho)$ among predictable $K_k$-valued processes.
The use of $\rho$ ensures convergence in $L^1$ also for the measure
$P(\dd\omega)\tr\eta_\omega(\dd t)$.

First consider scalar indicators $\mathbf1_E\mathbf1_{(s,t]}$,
$E\in\F_s^X$, which generate the predictable $\sigma$-field up to
time zero, a $\rho$-null set. Choose dyadic $u>s$ and $v\ge t$ with
$u<t$. As $u\downarrow s$ and $v\downarrow t$, replacing $(s,t]$ by
$(u,v]$ costs at most
$\E^P[\gamma_\omega((s,u])+\gamma_\omega((t,v])]$ in $L^1(\rho)$,
which tends to zero. For fixed $u,v$ let
$\mathcal G_m(u)=\sigma(X_{j2^{-m}}:j2^{-m}\le u)$, taking $m$ large
enough that $u,v$ are grid points. Since $s<u$, $E$ belongs to the
completed raw history at $u$, which by path continuity is the completion
of $\bigvee_m\mathcal G_m(u)$. Thus
$Z_m'=\E^P[\mathbf1_E\mid\mathcal G_m(u)]$ converges to $\mathbf1_E$
almost surely. Taking Borel versions in $[0,1]$ gives
\[
 \big\|(Z_m'-\mathbf1_E)\mathbf1_{(u,v]}\big\|_{L^1(\rho)}
 \le\E^P\big[|Z_m'-\mathbf1_E|(1+\tr[X]_1)\big]\longrightarrow0
\]
by dominated convergence. The monotone class theorem and common dyadic
refinement now give scalar density. Approximate each matrix entry and
project in the Frobenius norm onto the closed convex set $K_k$. This
projection is nonexpansive and preserves dependence on the sampled past.

Finally, $\dif[X]/\dd\gamma$ has Frobenius norm at most one and
$\log\det$ is Lipschitz on $K_k$ with constant $k\sqrt d$. Hence
$|\mathcal T_P(S)-\mathcal T_P(S')|\le(1+k\sqrt d)\|S-S'\|_{L^1(\rho)}$.
This proves $2\hn(P\mid\W_d)\ge\mathcal T_P(S)$ for every predictable
$K_k$-valued test.

\smalltitle{Optimisation on the two parts of the bracket}
Write $r=\dd t/\dd\gamma$, $A=\dif[X]/\dd\gamma$ and $D=\{r>0\}$.
The density in $\mathcal T_P(S)$ relative to $\rho$ is
$\tr((\Id-S)A)+r\log\det S$. On $D$, $A=ra$. In an eigenbasis of $a$,
Hadamard's inequality shows that replacing $S$ by its diagonal can
only increase this expression. Its maximum is therefore
\[
 r\sum_{j=1}^d\ \max_{k^{-1}\le z\le k}
       \{\lambda_j(a)(1-z)+\log z\}.
\]
A predictable maximiser is obtained by spectral calculus, clipping
$1/\lambda_j(a)$ to $[k^{-1},k]$ with $1/0=+\infty$. On $D^c$ take
$S=k^{-1}\Id$, giving the maximum $(1-k^{-1})\tr A$.
The maxima are nonnegative since $\Id\in K_k$, and increase as
$k\to\infty$. On $D$ their limit is $2r\Phi(a)$, infinite if $a$ is
singular. On $D^c$ it is $\tr A$. Since
$\mathbf1_{D^c}\dif[X]=\eta$, monotone convergence proves
\eqref{eq:entropy-lower}.
\end{proof}

\begin{proof}[Proof of Theorem~\ref{thm:sharp}]
The first inequality follows from \eqref{eq:distance}. For the second
we may assume finite actions. For $a,b\succ0$, put
$M=a^{1/4}b^{1/2}a^{1/4}$. Then
\begin{equation}\label{eq:matrix}
 \tr(a^{1/2}b^{1/2})-d-\tfrac12\log\det a-\tfrac12\log\det b
 =2\Phi(M)\ge0 ,
\end{equation}
with equality precisely when $b=a^{-1}$. Equations
\eqref{eq:action-terminal} and \eqref{eq:product} give the exact identity
\begin{equation}\label{eq:gap}
 2J_I(P)+2J_I(Q)-\E^{\pi^\circ}|X_1-Y_1|^2
 =4\E^{\pi^\circ}\int_0^1\Phi(a_t^{1/4}b_t^{1/2}a_t^{1/4})\dd t .
\end{equation}
Since $\AW(P,Q)^2\le\E^{\pi^\circ}|X_1-Y_1|^2$, this proves \eqref{eq:sharp}.

Applying Lemma~\ref{lem:entropy} to the two marginals gives
\eqref{eq:entropy}. Section~\ref{sec:examples} establishes sharpness.
\end{proof}

\paragraph{From martingale laws to terminal laws.}
For a centred law $\mu\in\mathcal P_2(\R^d)$, consider the martingale
bridge problems from $\delta_0$ to $\mu$ with Wiener reference
measure \cite{ContBridges2026}. Their value functions are the
\emph{least action} $\Jmin(\mu)$ and the \emph{least specific relative
entropy} $\hmin(\mu)$, defined by
\[
 \Jmin(\mu)=\inf_{P\in\M,\,P_1=\mu}J_I(P),\qquad
 \hmin(\mu)=\inf_{P\in\M,\,P_1=\mu}\hn(P\mid\W_d).
\]
The first measures the least cost, in the sense of \eqref{eq:action},
of modifying the quadratic covariation of Brownian motion to realise
$\mu$. The second minimises the lower limit of the relative entropy
per observation on refining dyadic grids. The relative entropy
$H(\mu\mid\gamma_d)$ compares only the terminal distributions.

Lemma~\ref{lem:entropy} gives $\Jmin(\mu)\le\hmin(\mu)$, with equality
at finite Gaussian relative entropy by Theorem~\ref{thm:values} below.
To compare both values with terminal relative entropy, we use the
Bass martingale \cite{Bass,BBST}
\begin{equation}\label{eq:bass-lift}
 X_t=\E[T(B_1)\mid\F_t^B],\qquad \BassLaw{\mu}=\Law(X),
\end{equation}
where $B$ is standard Brownian motion and $T=\nabla\varphi$ is the
Brenier map from $\gamma_d$ to $\mu$ \cite{Brenier1991}. We take the
continuous version on $[0,1]$ given by Brownian martingale representation.

\begin{proposition}[Entropy of the Bass martingale]\label{prop:bass}
If $H(\mu\mid\gamma_d)<\infty$, then
\begin{equation}\label{eq:bass-entropy}
 \Jmin(\mu)\le\hmin(\mu)\le h(\BassLaw{\mu}\mid\W_d)
 =J_I(\BassLaw{\mu})\le H(\mu\mid\gamma_d).
\end{equation}
The last inequality is an equality if and only if $\mu$ is Gaussian.
In fact the normalised relative entropies on the dyadic grids decrease
from $H(\mu\mid\gamma_d)$ to $J_I(\BassLaw{\mu})$.
\end{proposition}

\begin{proof}
Write $D^2\varphi=A\,\dd x+S$ for the Lebesgue decomposition of the
distributional Hessian. Both parts are positive semidefinite. Since
$\mu$ has a density, the change of variables theorem of
McCann~\cite[Theorem~4.4 and Remark~4.5]{McCann1997} gives $A\succ0$
almost everywhere and, with $m_2=\int |x|^2\mu(\dd x)$,
\begin{equation}\label{eq:bass-jacobian}
 H(\mu\mid\gamma_d)=\tfrac12(m_2-d)-\E\log\det A(B_1).
\end{equation}
In particular $\log\det A(B_1)$ is integrable.

Let $p_s$ denote the density of $N(0,s\Id)$ and $T_t=p_{1-t}*T$ for $t<1$.
Gaussian integration by parts with smooth cutoffs gives
$\int p_1\,\tr(D^2\varphi)=\E[B_1\cdot T(B_1)]<\infty$, since
$T\in L^2(\gamma_d)$. Thus the following convolutions are finite for
$0<t<1$. The heat equation and It\^o's formula give $X_t=T_t(B_t)$ and
$\dd X_t=\Gamma_t\dd B_t$, where
\begin{equation}\label{eq:bass-vol}
 \Gamma_t=DT_t(B_t)
 =\E[A(B_1)\mid\F_t^B]+(p_{1-t}*S)(B_t)\succ0 .
\end{equation}
Set $\Gamma_0=\int p_1\,D^2\varphi$ and $\Gamma_1=A(B_1)$.
The heat semigroup property gives
$\E[\Gamma_t\mid\F_s^B]=\Gamma_s$ for $0\le s<t<1$. For $t=1$ the
left-hand side is at most $\Gamma_s$ in the matrix order. Hence
$f(t)=\E\log\det\Gamma_t$ is nonincreasing by conditional Jensen and
monotonicity of $\log\det$. It is bounded between $f(1)$ and $f(0)$,
since $\log^+\det\Gamma_t\le\tr\Gamma_t$.

The rate of $X$ is $\Gamma_t^2$. By \eqref{eq:action-terminal} and
\eqref{eq:bass-jacobian},
\begin{equation}\label{eq:bass-gap}
 H(\mu\mid\gamma_d)-J_I(\BassLaw{\mu})
 =\int_0^1 \big(f(t)-f(1)\big)\dd t\ge0 .
\end{equation}
If $S\ne0$, strict positivity of the heat kernel makes the second term
in \eqref{eq:bass-vol} nonzero for every $0<t<1$, so $f(t)>f(1)$.
If $A$ is not almost everywhere constant, strict concavity gives the
same conclusion, since the conditional law of $B_1$ given $\F_t^B$ has
a strictly positive density. Equality therefore requires a constant
distributional Hessian, so $T$ is affine. Conversely, a Gaussian target
gives a constant $\Gamma$.

For the specific entropy, set $T_1=T$ and $t_i=i/n$. The map
$(x_i)_{i=1}^n\mapsto(T_{t_i}(x_i))_{i=1}^n$ is a convex gradient.
Its image of the Brownian grid law has a density. Indeed the grid law
is absolutely continuous with respect to the product of its marginals,
each $T_t$ for $0<t<1$ has positive definite derivative, and $\mu$ has
a density. Applying the same change of variables theorem in dimension
$nd$ gives
\begin{equation}\label{eq:bass-grid}
 \frac1n H\big((\BassLaw{\mu})^{[n]}\mid\W_d^{[n]}\big)
 =\tfrac12(m_2-d)-\frac1n\sum_{i=1}^n f(t_i).
\end{equation}
Indeed the Jacobian determinant is $\prod_i\det\Gamma_{t_i}$ and the
Gaussian exponent contributes $\tfrac n2(m_2-d)$ before normalisation,
by the martingale isometry. The right Riemann sums of $f$ increase
along dyadic refinements to $\int_0^1 f(t)\dd t$, proving the claim
by \eqref{eq:action-terminal}. For a related grid calculation for
invertible iterative Bass martingales in dimension one see
Kirchner~\cite[Lemma~3.8 and Theorem~3.9]{Kirchner2025}.
\end{proof}

\begin{corollary}[Refinement of Fathi's inequality]\label{cor:fathi}
For centred laws $\mu,\nu$ with finite second moments,
\begin{equation}\label{eq:fathi}
 \begin{aligned}
 W_2(\mu,\nu)^2
 &\le 2\Jmin(\mu)+2\Jmin(\nu)\\
 &\le 2\hmin(\mu)+2\hmin(\nu)\\
 &\le 2H(\mu\mid\gamma_d)+2H(\nu\mid\gamma_d).
 \end{aligned}
\end{equation}
If both Gaussian relative entropies are finite, the middle inequality
is an equality and the last inequality is strict whenever either law
is non-Gaussian. Equality throughout holds precisely for centred Gaussian
laws with inverse covariance matrices. The first inequality can be an
equality for distinct non-Gaussian laws of finite relative entropy.
\end{corollary}

\begin{proof}
Take the infimum in \eqref{eq:sharp} over $P_1=\mu$ and $Q_1=\nu$,
then apply Proposition~\ref{prop:bass}. The middle equality at finite
relative entropy follows from Theorem~\ref{thm:values} below. If equality
holds throughout, both laws are Gaussian by Proposition~\ref{prop:bass}. Their Bass martingales have constant rates
equal to the respective covariance matrices, so \eqref{eq:gap} forces
these matrices to be inverses. Section~\ref{sec:examples} proves the
converse and gives the non-Gaussian examples.
\end{proof}

If only $\mu$ is centred, apply \eqref{eq:fathi} to $\mu$ and the
translate of $\nu$ by minus its mean $m$. Adding $|m|^2$ throughout
restores $W_2(\mu,\nu)^2$ on the left and the original entropy sum on
the right. This recovers \cite[Theorem~1.1]{Fathi2018}, including the
freedom to translate the second Gaussian in the equality case.

\paragraph{A common Brownian filtration.}
Suppose both relative entropies are finite. Driving both Bass martingales
by $B$ gives a bicausal coupling. Indeed, $DT_t\succ0$ makes each $T_t$
injective for $0<t<1$, so both filtrations coincide with that of $B$,
also at time one by continuity. For the two Brenier maps $T_\mu,T_\nu$,
\eqref{eq:matrix} and the isometry give
\[
 W_2(\mu,\nu)^2\le\int |T_\mu-T_\nu|^2\dd\gamma_d
 \le 2J_I(\BassLaw{\mu})+2J_I(\BassLaw{\nu})
 \le 2H(\mu\mid\gamma_d)+2H(\nu\mid\gamma_d).
\]
For covariance matrices $D,D^{-1}$ the Gaussian Bass martingales are
$D^{1/2}B$ and $D^{-1/2}B$, and their terminal coupling is optimal.
The obstruction discussed by Courtade, Fathi and Mikulincer
\cite[Section~3.2, formula~(3)]{CourtadeFathiMikulincer2024}
concerns the particular martingale representations that minimise
their weighted quadratic cost.

\paragraph{Least action and least specific relative entropy.}
For results on Gantert's conjecture under regularity assumptions see
\cite{BackhoffUnterberger,ContBridges2026}. Remark~\ref{rem:binary}
shows why a finite terminal entropy alone cannot ensure
$h(P\mid\W_d)=J_I(P)$ for an individual martingale.

The terminal constraint poses a separate difficulty. In the
approximation by delayed volatilities of Backhoff and Kimani
Bellotto~\cite[Lemmas~3.3 and~3.4]{BackhoffBellotto}, the final
increment is conditionally Gaussian with positive definite
covariance. This precludes a compactly supported terminal law.
The following result applies to every prescribed centred terminal law
of finite Gaussian relative entropy.

\begin{theorem}[Approximation with a prescribed terminal law]\label{thm:values}
Let $\mu\in\mathcal P_2(\R^d)$ be centred. Then
\begin{equation}\label{eq:values}
 \hmin(\mu)=
 \begin{cases}
  \Jmin(\mu), & H(\mu\mid\gamma_d)<\infty,\\
  +\infty, & H(\mu\mid\gamma_d)=\infty,
 \end{cases}
 \qquad
 \Jmin(\mu)<\infty\ \Longleftrightarrow\
 \operatorname{Cov}(\mu)\succ0 .
\end{equation}
More precisely, if $H(\mu\mid\gamma_d)<\infty$, then for every $P\in\M$
with $P_1=\mu$ and $J_I(P)<\infty$ there exist $P^j\in\M$ such that
$P^j_1=\mu$ for every $j$ and
\begin{equation}\label{eq:recovery}
 h(P^j\mid\W_d)=J_I(P^j)\longrightarrow J_I(P).
\end{equation}
The martingales $X^j$ and $X$ with laws $P^j$ and $P$ can be realised
on the same probability space with $\E\sup_{t\le1}|X^j_t-X_t|^2\to0$.
\end{theorem}

By \eqref{eq:recovery}, when $H(\mu\mid\gamma_d)<\infty$ one may
restrict either infimum to laws satisfying $h(P\mid\W_d)=J_I(P)$
without changing its value. The proof in Appendix~\ref{sec:recovery}
adds a small independent martingale to regularise the increments,
then restores $\mu$ by a short conditional Bass martingale.
Lemma~\ref{lem:entropy} and \eqref{eq:values} imply that every minimiser
of lower specific relative entropy in this case also minimises the
action. The approximation does not establish attainment of either
infimum.
\begin{remark}[Effective domain of the least action]
The effective domain of $\mathcal J$ consists of all centred
probability measures with finite second moment whose support
is not contained in a proper linear subspace of $\R^d$.
In particular, $\mathcal J$ may be finite for singular
measures, including finitely supported measures.
By contrast, the least specific relative entropy is finite
if and only if $H(\mu\mid\gamma_d)<\infty$.
Thus the two functionals coincide on the effective domain
of the latter, which is strictly contained in that of
$\mathcal J$.
\end{remark}

\begin{remark}[An atomic midpoint and a smooth terminal density]\label{rem:binary}
Let $X$ be a continuous finite-action martingale starting at zero
with $X_1$ equally likely to be $-1$ or $1$, as constructed below.
Run $X$ at twice its speed up to time $1/2$, then add independent
Brownian increments up to time one. The resulting martingale has
finite action and terminal law
$\tfrac12 N(-1,1/2)+\tfrac12 N(1,1/2)$. This mixture has a smooth,
strictly positive density. Its Gaussian relative entropy is finite
by convexity. Yet every dyadic grid containing $1/2$ has infinite
relative entropy because the midpoint law is atomic.

For the construction, let $B$ be a scalar Brownian motion, put
$\tau(t)=1-\sqrt{1-t}$ and set
$X_t=\E[\operatorname{sgn}(B_1)\mid\F^B_{\tau(t)}]$.
This martingale is continuous up to time one almost surely.
Differentiating the Gaussian conditional mean gives
\[
 a_t=\frac{\exp(-B_{\tau(t)}^2/\sqrt{1-t})}{\pi(1-t)},\qquad
 \E\log a_t=-\log\pi-\log(1-t)-(1-t)^{-1/2}+1 .
\]
Thus $\E\int_0^1\log a_t\dd t=-\log\pi$ and
$J_I(\Law(X))=\tfrac12\log\pi$ by \eqref{eq:action-terminal}.
For the two-point law $\mu=\tfrac12(\delta_{-1}+\delta_1)$ itself,
every grid entropy is infinite, so
$\Jmin(\mu)\le\tfrac12\log\pi<\infty=\hmin(\mu)$.
\end{remark}
\paragraph{Improvement over Fathi's inequality.}
The improvement in Corollary~\ref{cor:fathi} can be arbitrarily
large, even for centred probability measures with smooth,
strictly positive densities and unit variance.

Let $X$ be the martingale with terminal law
$\tfrac12(\delta_{-1}+\delta_1)$ constructed in the preceding
remark, with $J_I(\mathrm{Law}(X))=\tfrac12\log\pi$, and let
$B$ be an independent Brownian motion. For $0<\varepsilon<1$,
put
\[
 X_t^\varepsilon
 =\sqrt{1-\varepsilon}\,X_t+\sqrt{\varepsilon}\,B_t.
\]
Its terminal law
\[
 \mu_\varepsilon
 =\tfrac12 N(-\sqrt{1-\varepsilon},\varepsilon)
 +\tfrac12 N(\sqrt{1-\varepsilon},\varepsilon)
\]
is centred, has unit variance and admits a smooth, strictly
positive density. The quadratic variation rate of
$X^\varepsilon$ is $(1-\varepsilon)a_t+\varepsilon$, where
$a_t$ is that of $X$. By convexity of $\Phi$ and $\Phi(1)=0$,
\[
 \mathcal J(\mu_\varepsilon)
 \le J_I(\mathrm{Law}(X^\varepsilon))
 \le (1-\varepsilon)J_I(\mathrm{Law}(X))
 =\tfrac{1-\varepsilon}{2}\log\pi.
\]
On the other hand, each Gaussian component of $\mu_\varepsilon$
has relative entropy $\tfrac12\log(1/\varepsilon)$ with respect
to $\gamma_1$. Since mixing two probability measures with
equal weights reduces their average relative entropy by at
most $\log 2$, we obtain
\[
 \tfrac12\log(1/\varepsilon)-\log 2
 \le H(\mu_\varepsilon\mid\gamma_1)
 \le \tfrac12\log(1/\varepsilon).
\]
Consequently, taking $\nu=\gamma_1$ in \eqref{eq:fathi} gives
\[
 W_2(\mu_\varepsilon,\gamma_1)^2
 \le 2\mathcal J(\mu_\varepsilon)
 \le (1-\varepsilon)\log\pi,
\]
whereas Fathi's upper bound diverges as
$\log(1/\varepsilon)$ when $\varepsilon\downarrow0$.
\section{Conservation laws and Legendre duality}\label{sec:duality}

The identity \eqref{eq:matrix} suggests looking for martingales with
reciprocal rates. A second requirement for simultaneous equality is an
optimal coupling at time one. A spatial gradient map will give both
properties.

\paragraph{Verification and excess action.}
In this section we allow arbitrary square-integrable initial values.
Let $c(t,x)\in\Spp$ be a continuous reference rate on
$[0,1]\times E$, where $E\subset\R^d$ is open. For an $E$-valued
continuous square-integrable martingale with law $P$, put $c_t=c(t,X_t)$,
$L_c(a)=\Phi(c^{-1/2}ac^{-1/2})$ and
\begin{equation}\label{eq:Jc}
 J_c(P)=\E^P\left[\int_0^1 L_{c_t}(a_t)\dd t    +\tfrac12\int_{[0,1]}\tr(c_t^{-1}\eta(\dd t))\right].
\end{equation}
A \emph{least-action bridge} between $\mu_0$ and $\mu_1$ minimises $J_c$
at finite cost over all such laws with these endpoints. We call the difference
between the action and its infimum  the excess action.

For $u\in C^{1,2}([0,1]\times E)$ set $B=c^{-1}-D_x^2u$. We call
\begin{equation}\label{eq:verification}
 B\succ0,\qquad
\zeta:=\tfrac12\log\det(c^{1/2}Bc^{1/2})-\partial_tu\ge0
\end{equation}
the verification inequality, and require $\zeta=0$ with $B\succ0$ for
the verification equation. The associated feedback rate is $a^\star=B^{-1}$.
A martingale with quadratic covariation rate $a$ satisfies $\dif[X]_t=a(t,X_t)\dd t$.
For $c=\Id$ the equation appears in the control problem of
Dolinsky and Zhang~\cite[Proposition~3.4]{DolinskyZhang}. 
Huesmann and Trevisan~\cite[Corollary~4.6]{HuesmannTrevisan} studied verification
in martingale transport with superlinear costs.

\begin{lemma}[Verification]\label{lem:verification}
Suppose \eqref{eq:verification} holds. For a martingale law $P$ with
endpoint laws $\mu_0,\mu_1$, write
\[
 \Delta_{\mu_0,\mu_1}u=\int u(1,x)\mu_1(\dd x)-\int u(0,x)\mu_0(\dd x).
\]
If $J_c(P)<\infty$ and $\{u(\tau,X_\tau):\tau\le1\text{ a stopping time}\}$
is uniformly integrable, then
\begin{equation}\label{eq:verification-gap}
 J_c(P)-\Delta_{\mu_0,\mu_1}u
 =J_{a^\star}(P)+\E^P\int_0^1\zeta(t,X_t)\dd t .
\end{equation}
Suppose $u$ solves the verification equation and the integrability
condition holds for every finite-action law with these endpoints.
If a finite-action martingale with feedback rate $a^\star$ connects
them, its law is a least-action bridge and $J_{a^\star}(P)$ is the
excess action.
\end{lemma}

\begin{proof}
Expansion of the determinants gives
\[
 L_c(a)-\partial_tu-\tfrac12\tr(aD_x^2u)=L_{a^\star}(a)+\zeta .
\]
In It\^o's formula the singular part contributes
$\tfrac12\tr(D_x^2u\,\eta)$, leaving $\tfrac12\tr(B\eta)$ in the
difference. Stop on exiting relatively compact subsets exhausting $E$.
The stopped stochastic integrals have mean zero by square integrability.
Uniform integrability of the endpoint terms and monotone convergence
of the nonnegative integrals give \eqref{eq:verification-gap}.
The residual action vanishes exactly when $\eta=0$ and
$a_t=a^\star(t,X_t)$ almost everywhere.
\end{proof}

\paragraph{Symmetries.}
Along a martingale with the feedback rate, derivatives of the potential
in directions preserving the reference give local martingales.
For the scalar first-order condition see \cite[Section~4]{MostExciting},
and for a log-determinant martingale on the simplex see
\cite[Lemma~6.4]{BWZExciting}. A general approach through symmetries of
stochastic control equations is developed in \cite{DeVecchiEtAl2021}.

\begin{proposition}[Conservation laws]\label{prop:conservation}
Let $u\in C^{1,2}([0,1]\times E)$ solve the verification equation, let $c$ be continuously
differentiable in space and let $X$ have feedback rate
$a=(c^{-1}-D_x^2u)^{-1}$. For random starts assume the local
martingales below have integrable initial values.
\begin{enumerate}
\item If $c=c(x)$, then $\partial_tu(t,X_t)=-\tfrac12\log\det(c^{-1}a)(t,X_t)$
is a local martingale.
\item For an affine field $V(x)=Mx+b$, the process
$V(X_t)\cdot\nabla u(t,X_t)$ is a local martingale if
$(V\cdot\nabla)c=Mc+cM^\top$. In particular, $\nabla u(t,X_t)$ is a
local martingale when $c=c(t)$.
\item The local martingale defined up to its initial value by
$\dd Y_t=(ca^{-1})(t,X_t)\dd X_t$ satisfies
\begin{equation}\label{eq:brackets}
 \dif[X,Y]_t=c(t,X_t)\dd t,\qquad
 \dif[Y]_t=(ca^{-1}c)(t,X_t)\dd t .
\end{equation}
For $c=c(t)$ we have
\begin{equation}\label{eq:grad-martingale}
 \dd(\nabla u(t,X_t))=D_x^2u(t,X_t)\dd X_t,\qquad
 \dd Y_t=\dd X_t-c(t)\dd(\nabla u(t,X_t)).
\end{equation}
\end{enumerate}
\end{proposition}

\begin{proof}
We use difference quotients of solutions to avoid differentiating the
equation. At fixed $(t,x)$ the function
\[
 F(H)=\tfrac12\log\det\big(c^{1/2}(c^{-1}-H)c^{1/2}\big)
\]
is concave, with derivative $K\mapsto-\tfrac12\tr(aK)$ at $H=D_x^2u$.
Thus every other local solution $v$ for the same reference satisfies
\begin{equation}\label{eq:concavity}
 \mathcal L(v-u)\le0,\qquad
 \mathcal L=\partial_t+\tfrac12\tr(aD_x^2).
\end{equation}
Suppose $v_h$ is a family of such solutions with $v_0=u$ and
$(v_h-u)/h\to g$ locally uniformly as $h\to0$ from either side.
Stop $X$ on leaving a relatively compact open subset of $E$ on which
the solutions are defined for all small $|h|$. For random starts we
work on the initial event that $X_0$ lies in this subset. By It\^o's
formula the stopped quotients evaluated along $X$ are supermartingales
for $h>0$ and submartingales for $h<0$. Passing to the limit gives
both inequalities for the stopped process $g(t,X_t)$. Exhausting $E$
proves the local martingale property.

If $c=c(x)$, use $v_h(t,x)=u(t+h,x)$. More precisely, for
$0<s<t<1$ and spatial exit time $\tau$, compare the quotients on
$[s,t\wedge\tau]$ on $\{\tau>s\}$, with $|h|<\min(s,1-t)$.
On $\{\tau\le s\}$ the stopped increment of $\partial_tu$ is zero.
The stopped martingale identities extend to times zero and one by
continuity and bounded convergence on each spatial compact set.
For the spatial assertion let $\psi_h$ be the affine flow of $V$.
The condition on $c$ gives
\[
 c(t,\psi_h x)=e^{hM}c(t,x)e^{hM^\top}
\]
by differentiation in $h$. Since $D\psi_h=e^{hM}$, the matrix
$c^{-1}-D_x^2v_h$ for $v_h(t,x)=u(t,\psi_h x)$ is the congruence
of $(c^{-1}-D_x^2u)(t,\psi_h x)$ by $e^{hM}$. The determinant factors
cancel in $F$, so $v_h$ solves the same equation. Its derivative at
zero is $V\cdot\nabla u$.

The stochastic integral defining $Y$ gives \eqref{eq:brackets}.
For $c=c(t)$ take the translations $\psi_h x=x+he_i$. With the same
stopping, the martingale parts of the quotients converge in $L^2$ at
each time to the stopped integral of $(D_x^2u\,e_i)^\top$ against $X$,
since their spatial gradients converge locally uniformly. For $h>0$
the finite variation parts start at zero and are decreasing by
\eqref{eq:concavity}. Their expected total variations tend to zero,
since the stopped quotients converge boundedly to a martingale.
This identifies the differential of $\partial_i u(t,X_t)$ and proves
\eqref{eq:grad-martingale} using $\Id-cD_x^2u=ca^{-1}$.
\end{proof}

\paragraph{The Legendre transform.}
Suppose now that $c\in\Spp$ is constant and $E=\R^d$.
For $w(t,x)=\tfrac12 x^\top c^{-1}x-u(t,x)$ the verification equation reads
\begin{equation}\label{eq:MA}
 \partial_t w=-\tfrac12\log\det(cD_x^2w),\qquad D_x^2w=a^{-1}\succ0 .
\end{equation}
Convex conjugacy for a parabolic Monge--Amp\`ere equation and a gradient
map between two diffusions with drift also appear in the analysis of
the Sinkhorn algorithm by Deb, Kim, Pal and Schiebinger~\cite{DebKimPalSchiebinger}.
Here the gradient map preserves the martingale property and produces
a second least-action bridge. For $c=\Id$, the invariance of
\eqref{eq:MA} follows from two identities at conjugate points.
Legendre conjugation reverses the sign of the time derivative and
inverts the spatial Hessian. Since $\log\det(H^{-1})=-\log\det H$,
both potentials solve the same equation.
The same computation shows that the Legendre transform exchanges
parabolic Monge-Amp\`ere equations with positive and negative powers of
the determinant \cite[Sec.~1]{DS12}. In dimension one,
$v=\partial_x^2 w$ solves the logarithmic fast diffusion equation after
reversing time, and the invariance of \eqref{eq:MA} corresponds to the
self-map in \cite[Theorem~4]{PI05}.
\begin{theorem}[Legendre duality]\label{thm:legendre}
Let $u\in C^{1,2}([0,1]\times\R^d)$ solve the verification equation
for constant $c$. Suppose $\lambda_-\Id\preceq a\preceq\lambda_+\Id$
for $0<\lambda_-\le\lambda_+<\infty$. Let $X$ be a continuous
square-integrable martingale with feedback rate $a$. Put
\begin{equation}\label{eq:legendre}
 T_t(x)=c\nabla w(t,x)=x-c\nabla u(t,x),\qquad
 Y_t=T_t(X_t),\qquad \wt w(t,y)=w^*(t,c^{-1}y),
\end{equation}
where $w^*$ denotes the Legendre transform in space.
Then $\wt w$ solves \eqref{eq:MA} with feedback rate
$\wt a(t,T_t(x))=ca(t,x)^{-1}c$. The process $Y$ is a square-integrable
martingale with feedback rate $\wt a$. Applying \eqref{eq:legendre} twice returns
$(w,X)$. Each process is the unique least-action bridge in law for its own
endpoints, and, with $a_t=a(t,X_t)$,
\begin{equation}\label{eq:actions}
 J_c(\Law(X))=\E\int_0^1L_c(a_t)\dd t,\qquad
 J_c(\Law(Y))=\E\int_0^1L_{a_t}(c)\dd t .
\end{equation}
\end{theorem}

\begin{proof}
Uniform convexity makes $\nabla w(t,\cdot)$ a global $C^1$ diffeomorphism.
The maximiser $x=T_t^{-1}(y)$ in the definition of $\wt w$ is jointly
continuous in $(t,y)$ by the uniform lower Hessian bound. Differentiating
in space and bounding the time difference quotient of the supremum by
evaluating at the two maximisers gives, at $y=T_t(x)$,
\[
 \nabla\wt w(t,y)=c^{-1}x,\qquad
 D_y^2\wt w(t,y)=c^{-1}a(t,x)c^{-1},\qquad
 \partial_t\wt w(t,y)=-\partial_t w(t,x).
\]
The two determinants in \eqref{eq:MA} are reciprocal, so $\wt w$
satisfies the same equation. The gradient identity gives the inverse
map and convex biconjugation gives the original potential.
Equation~\eqref{eq:grad-martingale} yields $\dd Y_t=ca_t^{-1}\dd X_t$.
The integrand is bounded and $T_0$ is Lipschitz, hence $Y$ is
square-integrable with the asserted rate. Finally
$L_c(ca^{-1}c)=L_a(c)$ by invariance of trace and determinant under
similarity, giving \eqref{eq:actions}.

Both $u$ and $\wt u(t,y)=\tfrac12y^\top c^{-1}y-\wt w(t,y)$ have
bounded Hessians and time derivatives. They have at most quadratic
growth uniformly in time, so Doob's inequality gives the uniform
integrability in Lemma~\ref{lem:verification} for every admissible
martingale. The lemma proves optimality and forces the corresponding
rate and zero singular part for every minimiser. Both rates are continuous,
bounded and uniformly elliptic. Their martingale problems are therefore
well posed by Stroock and Varadhan~\cite[Theorem~7.2.1]{StroockVaradhan},
which proves uniqueness in law for each bridge.
\end{proof}

For $c=\Id$, Dolinsky and Zhang~\cite[Proposition~3.4]{DolinskyZhang}
construct $C^{1,2}$ solutions for terminal data $g\in C_b^\infty(\R^d)$
with $D^2g\preceq(1-\alpha)\Id$ for some $\alpha>0$.
Their estimates \cite[(3.7) and (3.8)]{DolinskyZhang} bound $\Id-D^2u$
above and away from zero. Theorem~\ref{thm:legendre} therefore applies directly.
Section~\ref{sec:examples} gives an explicit non-Gaussian example with
bounded, uniformly elliptic rates.

\section{Equality cases and dual formulation}\label{sec:equality}

\subsection{Equality cases and least-action bridges}\label{subsec:equality-bridges}

For $P,Q\in\M$ of finite action we say that there is \emph{simultaneous
equality} if
\begin{equation}\label{eq:equality}
 W_2(P_1,Q_1)^2=2J_I(P)+2J_I(Q).
\end{equation}
By \eqref{eq:distance} and \eqref{eq:gap} this is equivalent to the
following two properties of the coupling $\pi^\circ$ of
Lemma~\ref{lem:coupling}. Its terminal coupling is optimal for the
quadratic cost and $b_t=a_t^{-1}$ for $\dd t\otimes\pi^\circ$-almost
every $(t,\omega)$.

\begin{proposition}[Optimality and uniqueness]\label{prop:optimality}
Under \eqref{eq:equality}, $P$ and $Q$ are least-action bridges for
their respective terminal laws. If the unique optimal terminal
coupling is given by $Y_1=F(X_1)$, then $Q$ is the unique least-action
bridge to $Q_1$ and its quadratic covariation is absolutely continuous.
In particular, if both terminal laws have densities, both bridges are
unique and both have absolutely continuous quadratic covariation.
\end{proposition}

\begin{proof}
Fixing $P$ and varying $Q$ with $Q_1$ fixed in Theorem~\ref{thm:sharp}
proves minimality of $Q$. Reversing the roles proves minimality of $P$.
For any other minimiser $Q'$ to $Q_1$, the same equality holds for
$P,Q'$. Hence in their coupling of Lemma~\ref{lem:coupling} we have
$Y_1=F(X_1)$ and, by immersion,
\begin{equation}\label{eq:conditional}
 Y_t=\E[F(X_1)\mid\F_t^X].
\end{equation}
This determines the law of $Y$ from $P$ alone. Moreover,
$Y_1=\E[Y_1\mid X]=\E[Y_1\mid W]$ by conditional independence.
The future increments of $W$ are independent of the joint past, so
$Y_t=\E[Y_1\mid\F_t^W]$. Brownian martingale representation implies
$\dif[Y]\ll\dd t$. If both terminal laws have densities, Brenier's
theorem~\cite{Brenier1991} gives the graph property in both directions.
\end{proof}

Thus equality at the endpoints can certify minimality even when the
feedback coefficients are unbounded. If in addition
$\hn(P\mid\W_d)=J_I(P)$, then $P$ also minimises specific relative
entropy for its endpoints, by Lemma~\ref{lem:entropy}. The same implication holds for $Q$.

\begin{corollary}[Distance between normalised dual bridges]\label{cor:duals}
Under Theorem~\ref{thm:legendre}, let $X_0=x_0$ be deterministic,
$y_0=T_0(x_0)$ and
\[
 U_t=c^{-1/2}(X_t-x_0),\qquad V_t=c^{-1/2}(Y_t-y_0).
\]
The joint law of $(U,V)$ is an optimal bicausal coupling. With
$P=\Law(U)$ and $Q=\Law(V)$,
\begin{equation}\label{eq:dual-distance}
 W_2(P_1,Q_1)^2=\AW(P,Q)^2
 =2J_c(\Law(X))+2J_c(\Law(Y)).
\end{equation}
\end{corollary}

\begin{proof}
The maps $T_t$ are invertible, so the two filtrations agree. At time one
$V_1$ is a function of $U_1$ with Jacobian
$c^{1/2}a(1,x)^{-1}c^{1/2}$ at $z=c^{-1/2}(x-x_0)$. It is therefore
the gradient of a convex function. Fenchel's inequality, with equality
on this graph, shows that the terminal pair maximises $\E[U_1\cdot V_1]$.
Hence it attains the quadratic minimum, which proves the first equality.

Put $A_t=c^{-1/2}a_tc^{-1/2}$. By \eqref{eq:brackets} the rates of
$U,V$ are $A_t,A_t^{-1}$ and $\dif[U,V]_t=\Id\dd t$. Thus
\[
 \E\tr[U-V]_1=\E\int_0^1\tr(A_t+A_t^{-1}-2\Id)\dd t
 =2\E\int_0^1\bigl(\Phi(A_t)+\Phi(A_t^{-1})\bigr)\dd t .
\]
The logarithmic determinants cancel. The last expression equals
$2J_I(P)+2J_I(Q)$, which gives \eqref{eq:dual-distance} by normalisation.
\end{proof}

\paragraph{A converse for smooth conditional expectations.}
Under simultaneous equality, one can recover the Legendre potential
from the optimal terminal map if its conditional expectation is smooth.

\begin{proposition}\label{prop:converse}
Assume \eqref{eq:equality} and suppose the unique optimal terminal
coupling has $Y_1=F(X_1)$. Under $P$ suppose
$\dif[X]_t=a(t,X_t)\dd t$ with $a$ continuous, bounded and uniformly
positive definite, and that $P_t$ has full support for $t>0$.
If $\E^P[F(X_1)\mid\F_t^X]=T(t,X_t)$ for some
$T\in C^{1,2}([0,1]\times\R^d;\R^d)$, then $T=\nabla w$ where
\[
 D_x^2w=a^{-1},\qquad
 \partial_t w=-\tfrac12\log\det D_x^2w .
\]
In particular, in the coupling of Lemma~\ref{lem:coupling},
$Y_t=\nabla w(t,X_t)$ and $X_t=\nabla w^*(t,Y_t)$.
\end{proposition}

\begin{proof}
By \eqref{eq:conditional} and continuity, $Y_t=T(t,X_t)$.
Both brackets are absolutely continuous by Proposition~\ref{prop:optimality}
and the hypothesis on $X$. Under $\pi^\circ$ both martingales are thus
stochastic integrals against $W$ with symmetric square roots of
reciprocal rates. Hence $\dif[Y,X]_t=\Id\dd t$.
It\^o's formula applied to $T(t,X_t)$ identifies the covariation and
the drift, giving
\[
 (D_xT)a=\Id,\qquad
 \partial_t T_i+\tfrac12\tr(aD_x^2T_i)=0,\qquad 1\le i\le d .
\]
The identities hold everywhere by continuity and full support.
Since $D_xT=a^{-1}$ is symmetric, take
$w(t,x)=\int_0^1 T(t,sx)\cdot x\dd s$. Then $\nabla w=T$ and
$\tr(aD_x^2T_i)=\partial_{x_i}\log\det D_x^2w$.
Consequently $\partial_t w+\tfrac12\log\det D_x^2w$ depends only on
time. Subtracting its time integral from $w$ gives the equation.
Uniform convexity gives the inverse gradient.
\end{proof}

\begin{remark}[Reciprocal rates]\label{rem:reciprocal}
In dimension one let $X,Y$ both follow $W$ up to time $1/2$.
Thereafter let their volatilities with respect to $W$ be
$f(X_{1/2})$ and $1/f(Y_{1/2})$, with $f(x)=3$ for $x>0$
and $f(x)=1/3$ otherwise. This is the coupling of
Lemma~\ref{lem:coupling}. The rates are reciprocal and its cost is
$\tfrac12(3-1/3)^2=32/9$. Instead drive $Y$ by $-\,\dd W$ up to
time $1/2$ and by $\dd W$ thereafter. The two volatilities then agree
on the second half almost surely, so the cost is $2$. Both couplings
are bicausal because the driving Brownian motion can be recovered
from either path up to each time. Thus the upper bound in
\eqref{eq:sharp} can be strict even when \eqref{eq:matrix} is an
equality throughout the first coupling.
\end{remark}

\begin{corollary}[One Wiener marginal]\label{cor:wiener}
For $P\in\M$ with finite action,
\begin{equation}\label{eq:wiener}
 2J_I(P)-\AW(P,\W_d)^2
   =4\E^P\int_0^1\Phi(a_t^{1/2})\dd t .
\end{equation}
Thus $\AW(P,\W_d)^2=2J_I(P)$ precisely when $a_t=\Id$ almost everywhere
for $\dd t\otimes P$, allowing a singular part of $\dif[X]$.
\end{corollary}

\begin{proof}
For any bicausal coupling with $Y\sim\W_d$, positivity of the joint
bracket implies $\dif[X,Y]_t=k_t\dd t$ since $\dif[Y]_t=\Id\dd t$.
For each unit vector $v$ it gives
$|v^\top k_tv|\le(v^\top a_tv)^{1/2}$. Summing in an eigenbasis of $a_t$
yields $\tr k_t\le\tr a_t^{1/2}$. The coupling in
Lemma~\ref{lem:coupling} attains this bound by \eqref{eq:brownian},
so \eqref{eq:gap} with $b_t=\Id$ proves \eqref{eq:wiener}.
\end{proof}

\subsection{Dual transport inequality and the functional Santal\'o gap}\label{subsec:dual-santalo}

We now turn to the dual formulation of the first inequality in
\eqref{eq:fathi}. Put $q(x)=\tfrac12|x|^2$, $k(x,y)=q(x-y)$ and
$f^k(y)=\inf_x\{k(x,y)-f(x)\}$. For a Borel function $f$ of at most
quadratic growth and $0\le t\le1$, define
\begin{equation}\label{eq:dual-value}
 S_t f(x)=\sup_{\substack{P\in\M\\J_I(P)<\infty}}
 \left\{\E^P f\big(x+\sqrt{1-t}\,X_1\big)-(1-t)J_I(P)\right\}.
\end{equation}
Thus $S_1 f=f$ and
\[
 \Lambda(f):=S_0 f(0)
 =\sup_{\mu}\left\{\int f\dd\mu-\Jmin(\mu)\right\},
\]
where $\mu$ ranges over centred laws with finite second moments.
Wiener measure gives a finite lower bound on $S_t f(x)$, which may
equal $+\infty$. Write $(f\oplus g)(x,y)=f(x)+g(y)$.

\begin{proposition}[Dual inequality and its equality cases]\label{prop:dual-propagation}
\leavevmode
\begin{enumerate}
\renewcommand{\theenumi}{(\alph{enumi})}
\renewcommand{\labelenumi}{\theenumi}
\item\label{it:dual-bound} For Borel functions $f,g$ of at most quadratic growth,
\begin{equation}\label{eq:dual-propagation}
 f\oplus g\le k \quad\Longrightarrow\quad
 S_t f(x)+S_t g(y)\le k(x,y),\qquad 0\le t\le1.
\end{equation}
The bound $\Lambda(f)+\Lambda(g)\le0$ for bounded continuous pairs
with $f\oplus g\le k$ is equivalent to the first inequality in
\eqref{eq:fathi}.

\item\label{it:dual-rigidity} Suppose $u,v$ solve \eqref{eq:verification} with equality
for $c=\Id$ under the regularity and ellipticity assumptions of
Theorem~\ref{thm:legendre}. Let $f=u(1,\cdot)$ and $g=v(1,\cdot)$
satisfy $f\oplus g\le k$. Then $S_t f=u(t,\cdot)$, $S_t g=v(t,\cdot)$
and, for every $t<1$,
\begin{equation}\label{eq:dual-rigidity}
 u(t,x)+v(t,y)=k(x,y)
 \quad\Longleftrightarrow\quad
 g=f^k\ \text{on }\R^d\ \text{ and }\ y=x-\nabla u(t,x).
\end{equation}
In particular, $\Lambda(f)+\Lambda(g)=0$ if and only if $g=f^k$
and $\nabla u(0,0)=0$.
\end{enumerate}
\end{proposition}

\begin{proof}
\ref{it:dual-bound} For finite-action laws $P,Q$, couple $X_1\sim P_1$ and $Y_1\sim Q_1$
optimally. With $\ell=1-t$, centring and \eqref{eq:sharp} give
\[
 \E k(x+\sqrt\ell X_1,y+\sqrt\ell Y_1)
 =k(x,y)+\tfrac\ell2 W_2(P_1,Q_1)^2
 \le k(x,y)+\ell\big(J_I(P)+J_I(Q)\big).
\]
Taking suprema proves \eqref{eq:dual-propagation}. For centred $\mu,\nu$,
the dual bound gives $\int f\dd\mu+\int g\dd\nu\le\Jmin(\mu)+\Jmin(\nu)$.
Taking the supremum over bounded continuous admissible pairs gives the
first inequality in \eqref{eq:fathi} by Kantorovich duality
\cite[Theorem~2.1]{GL10}. Conversely, that inequality suffices in the
preceding calculation since $\Jmin(P_1)\le J_I(P)$.

An equivalent formulation in the spirit of Maurey's
property~$(\tau)$ \cite{Mau91,GL10} is
\begin{equation}\label{eq:dual-tau}
 \Lambda(f)+\Lambda(Q_k(-f))\le0,\quad f\in C_b(\R^d),\qquad
 Q_k h(x)=\inf_y\{h(y)+k(x,y)\}.
\end{equation}
Indeed, $Q_k(-f)=f^k$ is bounded and continuous for such $f$,
$f\oplus f^k\le k$, and $f\oplus g\le k$ implies $g\le f^k$.
The coefficient $1/2$ in $k$ is sharp by the Gaussian equality cases
of Corollary~\ref{cor:fathi}.

\ref{it:dual-rigidity} For $t<1$, the rescaling $Z_s=x+\sqrt\ell X_{(s-t)/\ell}$,
$t\le s\le1$, maps martingales starting at zero bijectively to
martingales starting from $x$ at time $t$. It multiplies the action
by $\ell$, including its singular part. Lemma~\ref{lem:verification} on $[t,1]$ therefore
gives $S_t f(x)=u(t,x)$, with attainment under the feedback rate
of $u$. The same applies to $v$. The quadratic growth and existence
arguments are those of Theorem~\ref{thm:legendre}.

Set $w(t,\cdot)=q-u(t,\cdot)$. Theorem~\ref{thm:legendre} gives
another solution $\wt u(t,\cdot)=q-w(t,\cdot)^*=u(t,\cdot)^k$,
with terminal value $f^k$. Write $b,\wt a$ for the feedback rates
of $v,\wt u$ respectively. For $Y$ started at $(t,y)$ with rate $b$,
subtracting the two verification identities \eqref{eq:verification-gap} gives
\begin{equation}\label{eq:dual-deficit}
\begin{aligned}
 k(x,y)-u(t,x)-v(t,y)
 &=w(t,x)+w(t,\cdot)^*(y)-x\cdot y\\
 &\quad+\E_{t,y}\left[(f^k-g)(Y_1)
 +\int_t^1 L_{\wt a(s,Y_s)}(b(s,Y_s))\dd s\right].
\end{aligned}
\end{equation}
The first line on the right is the nonnegative Fenchel gap, which
vanishes exactly when $y=\nabla w(t,x)$. In the second line both
terms are nonnegative since $g\le f^k$ and $L_{\wt a}\ge0$. For $t<1$ the law of $Y_1$ has
full support. Indeed, given a ball about $z$, choose $r\in(t,1)$ close to
one and $R$ with $\mathbb P(|Y_r|\le R)>0$. Uniform ellipticity
allows a bounded Girsanov change of drift on $[r,1]$ to
$\mathbf1_{\{|Y_r|\le R\}}(z-Y_r)/(1-r)$. On this event the
conditional second moment of $Y_1-z$ under the equivalent law is at
most $d\lambda_+(1-r)$, where $b\preceq\lambda_+\Id$. This gives
positive probability to the ball. Thus equality forces $g=f^k$
everywhere by continuity. Conversely, if $g=f^k$, verification gives
$v(t,\cdot)=S_t(f^k)=\wt u(t,\cdot)$, proving \eqref{eq:dual-rigidity}.
\end{proof}

\begin{theorem}[Commutation with quadratic conjugacy]\label{thm:commutation}
For every bounded lower semicontinuous $f\colon\R^d\to\R$,
\begin{equation}\label{eq:dual-commutation}
 S_t(f^k)=(S_t f)^k,\qquad 0\le t\le1.
\end{equation}
Moreover, $S_0(f^{kk})=S_0 f$ and $q-S_0 f$ is convex.
If $f$ is even, then $\Lambda(f)+\Lambda(f^k)=0$.
\end{theorem}

\begin{proof}
At $t=1$ the identity is immediate.
For $\ell=1-t>0$ define $(\mathcal R_\ell f)(z)=\ell^{-1}f(\sqrt\ell\,z)$.
The identities
\[
 (\mathcal R_\ell f)^k=\mathcal R_\ell(f^k),\qquad
 S_t f(\sqrt\ell\,z)=\ell\,S_0(\mathcal R_\ell f)(z)
\]
reduce \eqref{eq:dual-commutation} to the case $t=0$.
For bounded Borel payoffs consider the Brownian control value of
Dolinsky and Zhang~\cite[(3.4)]{DolinskyZhang},
\[
 Bf(x)=\sup_\Sigma \E\left[
 f\left(x+\int_0^1\Sigma_s^{1/2}\dd W_s\right)
 -\int_0^1\Phi(\Sigma_s)\dd s\right],
\]
where $\Sigma$ ranges over positive definite processes predictable
in the Brownian filtration with $\E\int_0^1\tr\Sigma_s\dd s<\infty$. Each control of finite cost
gives a martingale law of the same cost, so $Bf\le S_0 f$.

For $h\in C_b^\infty(\R^d)$ with $D^2h\preceq(1-\alpha)\Id$ for some
$\alpha>0$, \cite[Proposition~3.4]{DolinskyZhang} and the verification argument in
Proposition~\ref{prop:dual-propagation}\ref{it:dual-rigidity} give $Bh=S_0 h$ and $S_0(h^k)=(S_0h)^k$. These identities extend
to every bounded $h$ with $q-h$ convex. Indeed such $h$ is Lipschitz
by boundedness and semiconcavity. For a standard mollifier $\rho_\epsilon$,
$h_\epsilon=(1-\epsilon)(\rho_\epsilon*h)$ converges uniformly to $h$
and $D^2h_\epsilon\preceq(1-\epsilon)\Id$. The three operators
$B,S_0$ and $h\mapsto h^k$ are nonexpansive in the uniform norm.

Finally, $h=f^{kk}=q-(q-f)^{**}$ is bounded, $q-h$ is convex,
$h\ge f$ and $h^k=f^k$. By \cite[Lemma~3.2]{DolinskyZhang},
\[
 S_0h=Bh=Bf\le S_0f\le S_0h .
\]
Thus $S_0(f^k)=S_0(h^k)=(S_0h)^k=(S_0f)^k$.
Since $f^k$ is bounded and continuous, applying the identity twice gives
$(S_0 f)^{kk}=S_0(f^{kk})=S_0 f$,
so $q-S_0 f$ is convex. If $f$ is even, reflection of the martingale
shows that $S_0 f$ is even. Hence $q-S_0 f$ is minimised at zero and
\[
 \Lambda(f^k)=(S_0 f)^k(0)=\inf_x\{q(x)-S_0 f(x)\}=-\Lambda(f).\qedhere
\]
\end{proof}

In the Bachelier model of Dolinsky and Zhang with initial price zero,
$\Lambda(f)=Bf(0)$ is the limiting exponential certainty equivalent
under their payoff assumptions
\cite[Assumption~2.2 and Theorem~2.3]{DolinskyZhang}. For two such
claims satisfying $f\oplus g\le k$ the limits sum to at most zero.
The sum vanishes if $f$ is even and $g=f^k$.

\begin{remark}[Linear tilts]\label{rem:linear-tilts}
Let $f$ be bounded and lower semicontinuous. Put $w=q-S_0 f$, a finite
convex function by Theorem~\ref{thm:commutation}. For
$\theta\in\R^d$ put $f_\theta(x)=f(x)+\theta\cdot x$. Since the laws
defining $\Lambda$ are centred, $\Lambda(f_\theta)=\Lambda(f)$. Moreover,
\[
 (f_\theta)^k(y)=f^k(y+\theta)-\theta\cdot y-q(\theta).
\]
Both $f_\theta$ and $Q_k(-f_\theta)=(f_\theta)^k$ have at most linear
growth, so \eqref{eq:dual-propagation} extends \eqref{eq:dual-tau} to
$f_\theta$. Applying \eqref{eq:dual-commutation} to $f$ gives
\begin{equation}\label{eq:linear-tilt}
 \Lambda(f_\theta)+\Lambda((f_\theta)^k)
 =S_0 f(0)+S_0(f^k)(\theta)-q(\theta)
 =-w(0)-w^*(\theta)\le0.
\end{equation}
Equality holds precisely for $\theta\in\partial w(0)$. This set is
nonempty, so every such $f$ yields equality after a linear tilt.
If $f$ is even, $\theta=0$ suffices.

If $\theta\in\partial w(0)$ and $P,Q$ attain the two suprema, then
\[
 J_I(P)+J_I(Q)
 =\int f_\theta\dd P_1+\int(f_\theta)^k\dd Q_1
 \le\tfrac12 W_2(P_1,Q_1)^2\le J_I(P)+J_I(Q)
\]
by \eqref{eq:sharp}. Thus \eqref{eq:equality} holds.
When $f=u(1,\cdot)$ under the hypotheses of
Proposition~\ref{prop:dual-propagation}\ref{it:dual-rigidity}, the unique tilt is
$\theta=-\nabla u(0,0)$. The feedback laws in Corollary~\ref{cor:duals}
for $u(t,x)+\theta\cdot x$, $c=\Id$ and $x_0=0$ attain both suprema.
\end{remark}

\paragraph{The functional Santal\'o inequality.}
For a Borel function $h$ of at most linear growth, write
\[
 \Lambda_\gamma(h)=\log\int e^h\dd\gamma_d,\qquad
 \dd\mu_h=e^{h-\Lambda_\gamma(h)}\dd\gamma_d,\qquad
 D(h)=\Lambda(h)-\Lambda_\gamma(h).
\]
If $\mu_h$ is centred, the Gibbs identity gives
\begin{equation}\label{eq:gibbs-action-gap}
 D(h)=\big[H(\mu_h\mid\gamma_d)-\Jmin(\mu_h)\big]
 +\left[\Lambda(h)-\int h\dd\mu_h+\Jmin(\mu_h)\right].
\end{equation}
Both terms are nonnegative by \eqref{eq:bass-entropy} and the definition
of $\Lambda$, respectively. For a bounded lower semicontinuous
function $f$, put $\Psi=q-f$. The identity
$f^k=q-\Psi^*$ gives the functional Santal\'o gap
\cite[Theorem~1.3 and Proposition~1.4]{Fathi2018},
\cite[Section~1]{CourtadeFathiMikulincer2024} in the form
\[
 \delta(f):=-\log\left[(2\pi)^{-d}\int e^{-\Psi(x)}\dd x
                         \int e^{-\Psi^*(y)}\dd y\right]
 =-\Lambda_\gamma(f)-\Lambda_\gamma(f^k).
\]

Let $\rho_t$ solve the heat equation $\partial_t\rho_t=\Delta\rho_t$
with $\rho_0=e^{-\Psi}$ and $0<\int\rho_0\dd x<\infty$.
For convex superlinear $\Psi$, Cordero-Erausquin, Gozlan, Nakamura
and Tsuji~\cite[Proposition~2]{CGNT25} show that the Legendre transform
$\psi_t=(-\log\rho_t)^*$ satisfies
\[
 \partial_t\psi_t(z)=|z|^2-\tr\bigl[(D^2\psi_t(z))^{-1}\bigr],
 \qquad t>0,\quad z\in\R^d.
\]
Using the Brascamp--Lieb inequality and an approximation argument,
they show that for every even log-concave $\rho_0$ the volume product
increases to $(2\pi)^d$ along both the heat and Fokker--Planck flows.
Thus the Santal\'o gap decreases to zero, strictly if $\Psi$ is
superlinear and $\rho_0$ is not a centred Gaussian~\cite[Theorem~3]{CGNT25}.

For the martingale action, the potential and its conjugate solve the
same equation~\eqref{eq:MA} when $c=\Id$. The commutation
identity~\eqref{eq:dual-commutation} extends this symmetry to bounded
lower semicontinuous data. For even $f$ it gives
$\Lambda(f)+\Lambda(f^k)=0$ without any convexity assumption on $q-f$.
Thus $\delta(f)$ is the sum of the entropy--action gaps $D(f)$ and
$D(f^k)$. When $\mu_f$ is centred and $f$ need not be even, the tilt
$m$ that centres the dual Gibbs law may differ from every tilt giving
equality in \eqref{eq:linear-tilt}. By Remark~\ref{rem:linear-tilts},
the Fenchel gap below vanishes precisely when $m$ is also an equality tilt.

\begin{corollary}[The functional Santal\'o gap]\label{cor:santalo-deficit}
Let $f$ be bounded and lower semicontinuous with $\mu_f$ centred.
Set $m=\int y\,\mu_{f^k}(\dd y)$ and $h=(f_m)^k$. Then
\begin{equation}\label{eq:santalo-deficit}
 \delta(f)=D(f)+D(h)+w(0)+w^*(m),\qquad w=q-S_0f.
\end{equation}
The three contributions $D(f)$, $D(h)$ and $w(0)+w^*(m)$ are
nonnegative. The Santal\'o gap $\delta(f)$ vanishes exactly when $f$ is constant almost
everywhere. For even $f$ it equals $D(f)+D(f^k)$.
\end{corollary}

\begin{proof}
Since $e^{h(y)}\gamma_d(\dd y)$ is the translate of
$e^{f^k}\gamma_d$ by $-m$, $\mu_h$ is centred and
$\Lambda_\gamma(h)=\Lambda_\gamma(f^k)$. Applying \eqref{eq:linear-tilt} in Remark~\ref{rem:linear-tilts} at
$\theta=m$ gives \eqref{eq:santalo-deficit}. The nonnegativity of
$D(f)$ and $D(h)$ follows from \eqref{eq:gibbs-action-gap}, and
$w(0)+w^*(m)\ge0$ by Fenchel's inequality. If the gap
vanishes, Proposition~\ref{prop:bass} forces $\mu_f$ to be Gaussian.
Boundedness of $f$ then gives $\mu_f=\gamma_d$. Conversely, if $f=C$
almost everywhere, lower semicontinuity gives $f\le C$ everywhere and
the density of $\{f=C\}$ gives $f^k\equiv-C$. For even $f$, $m=0$ and $0\in\partial w(0)$.
\end{proof}

The second term in \eqref{eq:gibbs-action-gap} can be strictly
positive even for smooth even data. For $d=1$ take $f(x)=\cos(2x)$.
Since $q-f$ is not convex, $f^{kk}=q-(q-f)^{**}$ exceeds $f$ on
a nonempty open set. By Theorem~\ref{thm:commutation},
$\Lambda(f)=\Lambda(f^{kk})$. Testing the latter at $\mu_f$ bounds the
second term below by $\int(f^{kk}-f)\dd\mu_f>0$.

\paragraph{A strictly positive Fenchel gap.}
The preceding example is even, so the last term in
\eqref{eq:santalo-deficit} vanishes. We show that this term can be
strictly positive even for smooth bounded $f$ with $q-f$ uniformly
convex. Let $Z\sim\gamma_1$ and, for small real $\varepsilon$, put
\[
 g(x)=\cos x+\sin(2x)-2e^{-3/2}\sin x,\qquad
 f(x)=\log(1+\varepsilon g(x)).
\]
Then $1-f''=1+O(\varepsilon)$ uniformly and $\mu_f$ is centred since
$\E[Zg(Z)]=\E[g'(Z)]=0$. Put $A=g^2-\tfrac12(g')^2$. Its odd part
is $2\sin(3x)-3e^{-3/2}\sin(2x)$, so
\[
 C:=\E[ZA(Z)]=6(e^{-9/2}-e^{-7/2})\ne0 .
\]
The minimiser defining $f^k(y)$ satisfies $x-y=f'(x)$, hence
$x=y+\varepsilon g'(y)+O(\varepsilon^2)$ uniformly. Substitution gives
\[
 e^{f^k(y)}=1-\varepsilon g(y)+\varepsilon^2 A(y)+O(\varepsilon^3),
 \qquad m=C\varepsilon^2+O(\varepsilon^3).
\]

To compute the tilt giving equality in \eqref{eq:linear-tilt}, solve
on the circle $\R/(2\pi\mathbb Z)$
\[
 \partial_s U=-\tfrac12\log(1-U_{xx}),\qquad U(0,\cdot)=f,\qquad 0\le s\le1.
\]
For small $|\varepsilon|$ the solution is analytic in $\varepsilon$
in $C^{1+\alpha/2,2+\alpha}$, $0<\alpha<1$. Indeed, the map
$U\mapsto(\partial_sU+\tfrac12\log(1-U_{xx}),U(0,\cdot))$ is analytic
near zero and its derivative there is the heat operator with initial
trace, an isomorphism onto $C^{\alpha/2,\alpha}\times C^{2+\alpha}$
by the parabolic Schauder estimates. The analytic implicit function
theorem applies. Lemma~\ref{lem:verification} applied to
$u(t,x)=U(1-t,x)$ gives $S_0f=U(1,\cdot)$ since $u$ is bounded and
the uniformly elliptic feedback rate $(1-u_{xx})^{-1}$ attains the
supremum.

Write $\mathsf P_s$ for the heat semigroup with generator
$\tfrac12\partial_{xx}$ and $G_s=\mathsf P_s g$. The identity
$(\partial_s-\tfrac12\partial_{xx})(G_s')^2=-(G_s'')^2$
gives the second-order term directly. Matching the coefficients
in the equation and the initial condition yields
\[
 U(s,\cdot)=\varepsilon G_s-\tfrac12\varepsilon^2\mathsf P_s A
            -\tfrac14\varepsilon^2(G_s')^2+O(\varepsilon^3).
\]
Since $G_1'(0)=0$ and $(\mathsf P_1 A)'(0)=C$, the unique equality
tilt is $\theta_* = w'(0)=-U_x(1,0)=\tfrac12 C\varepsilon^2+O(\varepsilon^3)$.
Thus $m\ne\theta_*$ for all sufficiently small nonzero $\varepsilon$.
As $(w^*)'(\theta_*)=0$ and $(w^*)''=1+O(\varepsilon)$ uniformly,
\[
 w(0)+w^*(m)=w^*(m)-w^*(\theta_*)
 =\tfrac18 C^2\varepsilon^4+O(|\varepsilon|^5)>0.
\]

\section{Gaussian, periodic and lognormal examples}\label{sec:examples}

\paragraph{Inverse covariance matrices.}
For $D\in\Spp$ and a standard $d$-dimensional Brownian motion $W$, let
$X=D^{1/2}W$ and $Y=D^{-1/2}W$. The potential
\[
 w(t,x)=\tfrac12 x^\top D^{-1}x+\tfrac t2\log\det D
\]
solves \eqref{eq:MA} with $c=\Id$ and gives $Y_t=\nabla w(t,X_t)$.
Writing $P,Q$ for their laws, independence of the Gaussian increments
gives $n^{-1}H(P^{[n]}\mid\W_d^{[n]})=\Phi(D)=J_I(P)$ for every $n$,
and similarly for $Q$ with $D^{-1}$. Thus all bounds in
Theorem~\ref{thm:sharp} are equalities, with common value
$\tr(D+D^{-1}-2\Id)$. Taking $D\ne\Id$ proves sharpness.
Here the two specific relative entropies equal the relative entropies of
the terminal laws with respect to $\gamma_d$, recovering the centred
equality cases of Fathi's inequality.

\paragraph{A non-Gaussian pair with bounded, uniformly elliptic rates.}
Fix $r>0$, put $s=s(t)=r+(1-t)/2$ and set
\begin{equation}\label{eq:periodic-rates}
 a_\pm(t,x)=\frac{\cosh s\pm\cos x}{\sinh s},\qquad
 \kappa(t,x)=\frac{1}{a_+(t,x)}.
\end{equation}
Both rates lie between $\tanh(r/2)$ and $\coth(r/2)$ on
$[0,1]\times\R$. We use a periodic solution of the logarithmic diffusion
equation, rescaled from \cite[solution~$6'$]{PopovychVaneevaIvanova}.
Indeed, for $\widehat\kappa(s,x)=\sinh s/(\cosh s+\cos x)$,
\[
 \partial_s\widehat\kappa=\frac{1+\cosh s\cos x}{(\cosh s+\cos x)^2}
             =\partial_{xx}\log\widehat\kappa,\qquad
 \partial_t \kappa=-\tfrac12\partial_{xx}\log \kappa .
\]
Define
\[
 w(t,x)=\int_0^x(x-z)\kappa(t,z)\dd z
              -\tfrac12\int_0^t\log \kappa(u,0)\dd u .
\]
Then $w_{xx}=\kappa$ and $w_t=-\tfrac12\log \kappa$ since $\kappa_x(t,0)=0$.
Thus $u(t,x)=x^2/2-w(t,x)$ satisfies all the hypotheses of
Theorem~\ref{thm:legendre} for $c=1$.

Let $X_0=0$, $\dd X_t=\sqrt{a_+(t,X_t)}\dd B_t$ and
$Y_t=T_t(X_t)$ with $T_t(x)=w_x(t,x)$. Integration gives
$\tan(T_t(x)/2)=\tanh(s/2)\tan(x/2)$ on $(-\pi,\pi)$, with the
increasing extension $T_t(x+2\pi)=T_t(x)+2\pi$. Equivalently,
\[
 \cos T_t(x)=\frac{1+\cosh s\cos x}{\cosh s+\cos x},\qquad
 a_-(t,T_t(x))=a_+(t,x)^{-1}.
\]
Hence $Y_0=0$ and $\dd Y_t=\sqrt{a_-(t,Y_t)}\dd B_t$.
By Theorem~\ref{thm:legendre} and Corollary~\ref{cor:duals} the two
laws are unique least-action bridges and attain \eqref{eq:equality}.
Neither terminal law is Gaussian. Otherwise the corresponding bridge
would be a constant multiple of Brownian motion, by uniqueness and the
Gaussian example above. Its positive-time marginals would then have full
support, contradicting the spatial dependence of its continuous rate.
The two terminal laws are distinct since the rates at $(0,0)$ differ
from one, so the sum of the actions is positive.

Both bridges also attain the specific entropy bound. To see this, write
$U$ for either process, $\sigma$ for its volatility and
$F(t,x)=\int_0^x\sigma(t,z)^{-1}\dd z$. Then
$Z_t=F(t,U_t)$ satisfies $\dd Z_t=\dd B_t+\beta_t\dd t$ with
$\beta_t=(\partial_t F-\tfrac12\partial_x\sigma)(t,U_t)$.
The coefficient bounds give $|\beta_t|\le C(1+|U_t|)$, so
\[
 H(\Law(Z)\mid\mathbb{W}_1)\le\tfrac12\E\int_0^1|\beta_t|^2\dd t<\infty .
\]
Indeed, for $\tau_m=\inf\{t:\int_0^t|\beta_s|^2\dd s\ge m\}\wedge1$,
Girsanov's theorem makes $B+\int_0^{\cdot\wedge\tau_m}\beta_s\dd s$
Brownian under the probability with density
$\exp(-\int_0^{\tau_m}\beta_s\dd B_s-\tfrac12\int_0^{\tau_m}|\beta_s|^2\dd s)$.
Relative entropy decreases under this path map, giving the bound
for the truncated drift. Lower semicontinuity gives the result as
$m\to\infty$. Write $H_n(U)=H(\Law(U)^{[n]}\mid\mathbb{W}_1^{[n]})$.
Changing variables at $t_i=i/n$ gives
\[
 \frac2n H_n(U)=\frac2n H_n(Z)
  +\E\sum_{i=1}^n\big((\Delta_i U)^2-(\Delta_i Z)^2\big)
  -\frac1n\sum_{i=1}^n\E\log\sigma^2(t_i,U_{t_i}).
\]
The first term tends to zero by the path entropy bound. The second
tends to $\E[U]_1-1$ by the isometry and
$\sum_i\E|\int_{t_{i-1}}^{t_i}\beta_t\dd t|^2
\le n^{-1}\E\int_0^1|\beta_t|^2\dd t$.
The last term converges by bounded continuity. Equation
\eqref{eq:action-terminal} now gives $h(\Law(U)\mid\mathbb{W}_1)=J_I(\Law(U))$.

\paragraph{A Gaussian martingale with a singular clock.}
Let $\nu$ be the Cantor probability measure, $s>0$ and $P$ the law of
$X_t=W_t+B_{s\nu([0,t])}$, with $W,B$ independent scalar Brownian
motions. For $Q=\mathbb{W}_1$,
\[
 W_2(P_1,Q_1)^2=(\sqrt{1+s}-1)^2<s
 =\AW(P,Q)^2=2J_I(P).
\]
Indeed, $\dif[X]=\dd t+s\nu$ and Corollary~\ref{cor:wiener} applies.
In fact $2h(P\mid\mathbb{W}_1)=s$ as well. On the uniform grid of $n$ intervals
$I_i$, independence of increments gives
\[
 \frac2n H(P^{[n]}\mid\mathbb{W}_1^{[n]})
 =s-\frac1n\sum_i\log(1+ns\nu(I_i)).
\]
If $p_n$ is the fraction of cells meeting the Cantor set, then $p_n\to0$
since the set is compact and Lebesgue-null. By concavity the logarithmic
average is at most $p_n\log(1+s/p_n)\to0$.
Thus equality in the one-sided entropy bound can hold for $P\ne\mathbb{W}_1$.

Thus equality in F\"ollmer's transport inequality can
hold even when $P$ and $\mathbb W_1$ are mutually
singular. Indeed, $[X]_1=1+s$ almost surely under $P$,
whereas $[X]_1=1$ almost surely under $\mathbb W_1$.

F\"ollmer's proof of \cite[ Theorem~32, (60)]{FoellmerCouplings} forces the density of the quadratic
variation to be one. The singular part can still be nonzero, as this example shows.

\paragraph{Reflected lognormal martingales.}
Fix $b>1$. For a scalar Brownian motion $W$ put
\begin{equation}\label{eq:lognormal}
 M_t=\int_0^t\frac{\dd W_s}{\sqrt{b-s}},\qquad
 X_t=\sqrt{b-t}\,e^{M_t},\qquad Y_t=-\sqrt{b-t}\,e^{-M_t}.
\end{equation}
This is the Wiener case of the lognormal bridge in
\cite{ContBridges2026}, paired with its Legendre dual.
It\^o's formula gives
\[
 \dd X_t=e^{M_t}\dd W_t,\qquad
 \dd Y_t=e^{-M_t}\dd W_t,\qquad
 Y_t=-\frac{b-t}{X_t}.
\]
The last map is the derivative on $(0,\infty)$ of
$w(t,x)=-(b-t)\log x+f(t)$, where $f'(t)=-\tfrac12\log(b-t)$.
It solves \eqref{eq:MA} for $c=1$. The rates are unbounded on their
state spaces, so we verify equality directly.

Write $U=X-\sqrt b$, $V=Y+\sqrt b$, $P=\Law(U)$ and $Q=\Law(V)$.
The processes $U$ and $-V$ have the same law. For
$v_t=\E M_t^2=\log(b/(b-t))$ we have $\E e^{\pm2M_t}=e^{2v_t}$, hence
\[
 \E[U]_1=\E[V]_1=\int_0^1\frac{b^2}{(b-t)^2}\dd t=\frac b{b-1},
 \qquad [U,V]_1=1 .
\]
In particular the martingales are square-integrable. The expected
logarithms of the rates vanish. By \eqref{eq:action-terminal},
$J_I(P)=J_I(Q)=1/(2(b-1))$. The invertible relation in
\eqref{eq:lognormal} gives bicausality and the terminal map is increasing.
The terminal coupling is therefore optimal, so
\begin{equation}\label{eq:lognormal-value}
 W_2(P_1,Q_1)^2=\AW(P,Q)^2=\frac{2}{b-1}=2J_I(P)+2J_I(Q).
\end{equation}
Both terminal laws have densities. Proposition~\ref{prop:optimality}
gives uniqueness of the two least-action bridges.

Finally set $t_i=i/n$ and $\ell_i=v_{t_{i+1}}-v_{t_i}$. Given
$X_{t_i}=x$, the next observation has law
$x\exp(\sqrt{\ell_i}Z-\ell_i/2)$ with $Z\sim N(0,1)$. Its differential
entropy is $\log x-\ell_i/2+\tfrac12\log(2\pi e\ell_i)$ by change of
variables. The chain rule relative to Gaussian increments of variance
$1/n$, together with $\E\log X_{t_i}=\tfrac12\log(b-t_i)$, yields
\[
 \frac2n H(P^{[n]}\mid\mathbb{W}_1^{[n]})
 =\E[U]_1-1-\frac1n\sum_{i=0}^{n-1}\log\big(n(b-t_i)\ell_i\big)
       +\frac{v_1}{n}.
\]
Since $n(b-t_i)\ell_i\to1$ uniformly in $i$, we have
$h(P\mid\mathbb{W}_1)=J_I(P)$ and, by reflection, $h(Q\mid\mathbb{W}_1)=J_I(Q)$.
Thus \eqref{eq:lognormal-value} gives equality also in \eqref{eq:entropy}.
Each bridge uniquely minimises both criteria. Thus the first two
inequalities in \eqref{eq:fathi} are equalities for this pair.
Independent Brownian coordinates, identical for the two processes,
extend these examples to every dimension.

\paragraph{Comparison with the Bass martingale.}
Put $\mu=P_1$, $\nu=Q_1$ and $v=v_1=\log(b/(b-1))$. The increasing
transport from $\gamma_1$ to $\mu$ is
$T(z)=\sqrt{b-1}\exp(\sqrt v\,z)-\sqrt b$. Its Bass martingale is
$\sqrt b\big(\exp(\sqrt v B_t-vt/2)-1\big)$, so
$f(t)=\tfrac12(\log(bv)-vt)$ in \eqref{eq:bass-gap}. Consequently
\begin{align*}
 2J_I(\BassLaw{\mu})-2\Jmin(\mu)
 &=\frac v2-\log(bv)=\log\frac{2\sinh(v/2)}{v}>0,\\
 2H(\mu\mid\gamma_1)-2J_I(\BassLaw{\mu})&=\frac v2>0 .
\end{align*}
The same identities hold for $\nu$ by reflection. Driven by a common
Brownian motion, the two Bass martingales couple the terminal laws
optimally since both terminal maps are increasing. Yet each has
strictly greater action than the corresponding least-action bridge.
Their volatilities have product $bv\exp(-vt)$, whereas the two
least-action bridges have reciprocal volatilities at every time.

\paragraph{Prescribing the lognormal terminal law.}
The equality in \eqref{eq:lognormal-value} extends to arbitrary lognormal
parameters by a symmetry of Theorem~\ref{thm:sharp}. For an invertible
matrix $L$ write $L_\#P$ for the law of $LX$ under $P$, and set
\[
 C_L(P)=\E^P\big[|LX_1|^2-|X_1|^2\big]-2\log|\det L| .
\]
By \eqref{eq:action-terminal},
$2J_I(L_\#P)=2J_I(P)+C_L(P)$. The same identity holds for twice the
normalised entropy on every uniform grid. Indeed, the change of variables
on the $n$ increments gives the Jacobian $|\det L|^n$ and the Gaussian
exponents contribute
$\tfrac n2\E^P\sum_i(|L\Delta_i X|^2-|\Delta_i X|^2)$
to the transformed entropy. The martingale isometry gives the stated
correction after multiplication by $2/n$. The correction is finite, so
the identity also holds when the grid entropy is infinite.

Now apply $L$ to the first path and $L^{-\top}=(L^{-1})^\top$ to the
second. This gives bijections on bicausal couplings and on terminal
couplings, preserving $X_1\cdot Y_1$. Both squared transport distances
therefore change by $C_L(P)+C_{L^{-\top}}(Q)$, since the log determinants
cancel. All equalities in Theorem~\ref{thm:sharp} are preserved.

In dimension one fix $x_0,v>0$ and take $b=(1-e^{-v})^{-1}$ and
$L=x_0/\sqrt b$ in \eqref{eq:lognormal}. Then $X^*=x_0+LU$ satisfies
\[
 \dd X_t^*=\frac{X_t^*}{\sqrt{b-t}}\dd W_t,\qquad
 X_1^*\ \overset{\mathrm{law}}{=}\ x_0\exp(\sqrt v Z-v/2).
\]
After translating the starting point, Proposition~\ref{prop:optimality}
and the entropy identity give the unique minimiser of both criteria
for this terminal law. With $\mathbb{W}_1^{x_0}$ denoting Wiener measure
started at $x_0$, its value is
\[
 h(\Law(X^*)\mid\mathbb{W}_1^{x_0})=J_I(\Law(X^*))
 =\tfrac12\left\{x_0^2(e^v-1)-1-\log\big(x_0^2(1-e^{-v})\big)\right\}.
\]
This recovers the Wiener case of the bridge formula in
\cite{ContBridges2026} from equality in the transport inequality.

\appendix
\section{Approximation with a prescribed terminal law}\label{sec:recovery}

We prove Theorem~\ref{thm:values}. For a square-integrable martingale $V$ starting at zero, write
$J_I(V)=J_I(\Law(V))$ and
$H_n(V)=H(\Law(V)^{[n]}\mid\W_d^{[n]})$.
Projection onto the last observation gives
$H_n(V)\ge H(\Law(V_1)\mid\gamma_d)$. This proves the assertion about
$\hmin$ when the terminal relative entropy is infinite.

\paragraph{Finiteness of the action.}
If $\operatorname{Cov}(\mu)$ is singular, there is a nonzero $v$ with
$v\cdot X_1=0$ almost surely. Thus $v\cdot X_t=0$ for all $t$, so its rate is singular almost
everywhere and the action is infinite.

Conversely, suppose $\operatorname{Cov}(\mu)\succ0$. Let $T=\nabla\varphi$
transport $\gamma_d$ optimally to $\mu$ and let $M=D^2\varphi$ be the
positive semidefinite matrix of Hessian measures. Some ball $K_R=\{x:|x|\le R\}$
satisfies $M(K_R)\succeq c\Id$ for $c>0$.
Otherwise the decreasing kernels of $M(K_n)$, $n\ge1$, have a common
nonzero vector $v$. Positivity gives $Mv=0$ as a measure, so
$v\cdot T$ has zero distributional gradient and is constant almost
everywhere. This contradicts the covariance assumption.

As in the proof of Proposition~\ref{prop:bass}, the Bass martingale
at time $s\in(0,1)$ has volatility $\Gamma_s=(p_{1-s}*M)(B_s)$.
Here only $T\in L^2(\gamma_d)$ is needed for the convolution and
It\^o formula. In particular,
\[
 \Gamma_s\succeq c\,[2\pi(1-s)]^{-d/2}
 \exp\!\left(-\frac{(|B_s|+R)^2}{2(1-s)}\right)\Id .
\]
Consequently $\E(\log\det\Gamma_s)^-\le C/(1-s)$.
Run this martingale at time $\tau(t)=1-\sqrt{1-t}$. Its rate is
$\tau'(t)\Gamma_{\tau(t)}^2$. Since $\tau'\ge1/2$ and
$(1-\tau(t))^{-1}$ is integrable, the negative part of the log
determinant is integrable. The positive part is bounded by the trace,
whose integral has finite expectation. Equation~\eqref{eq:action-terminal}
therefore gives finite action.

\paragraph{Regularisation of the increments.}
Let $X$ have law $P\in\M$ of finite action. Independently of $X$, take
a $d$-dimensional Brownian motion $B$ and set $Z_t=F(t,B_t)$, where
\[
 F_j(t,x)=b\,\E\tanh(x_j+\sqrt{1-t}\,G),\qquad G\sim N(0,1).
\]
Here $b>0$ will be chosen below. This is a bounded martingale with
$Z_1=b\tanh B_1$ coordinatewise. Its volatility $D_t=D_xF(t,B_t)$ is
diagonal. Since $\operatorname{sech}^2 u\ge e^{-2|u|}$, we have
\begin{equation}\label{eq:noise-derivative}
 c_b e^{-2|x_j|}\le\partial_j F_j(t,x)\le b,\qquad 0\le t\le1,
\end{equation}
for a constant $c_b>0$. The first time and second space derivatives
of $F$ are bounded by the heat equation and the bounded derivatives of
$\tanh$. For $0<\varepsilon<1/2$ put
\[
 Y=(1-\varepsilon)X+\varepsilon Z,\qquad \xi=Y_1,\qquad
 A_t=(1-\varepsilon)^2a_t+\varepsilon^2 D_tD_t^\top .
\]
Independence gives $\dif[Y]_t=A_t\dd t+(1-\varepsilon)^2\eta(\dd t)$.
In particular $J_I(Y)<\infty$, since $A_t\succeq(1-\varepsilon)^2a_t$.

\begin{lemma}[Entropy after regularisation]\label{lem:regularised-grids}
For this martingale, along all uniform grids,
\begin{equation}\label{eq:upper-grids}
 \limsup_{n\to\infty}\frac{H_n(Y)}n
 \le J_I(Y)=\frac12\left(\E|\xi|^2-d-\E\int_0^1\log\det A_t\dd t\right).
\end{equation}
\end{lemma}

\begin{proof}
Let $t$ be uniform on $[0,1)$, independent of the processes, and put
$s=\lfloor nt\rfloor/n$, $\Delta V=V_{s+1/n}-V_s$. Write $\mathcal G_n$
for the information consisting of $t$ and the joint past of $X,B$ at
$s$. In this proof expectations include the random time $t$.
Conditionally on $\mathcal G_n$, the increments of $X$ and $Z$ are
independent.

\smalltitle{Approximation of the martingale increment}
Use the decomposition $X=\int\sigma\dd W+N$ from the proof of
Lemma~\ref{lem:coupling}, with $\sigma=a^{1/2}$ and
$\dif[N]=\eta$. Let $C_n(t)$ be the average of $\sigma$ on
$[s-1/n,s]$ for $s>0$ and zero for $s=0$. These past averages converge
to $\sigma$ in $L^2(\dd t\otimes P)$ by contraction and approximation
by functions continuous in time. By the isometry,
\[
 \E\left|\sqrt n\int_s^{s+1/n}(\sigma_u-C_n(t))\dd W_u\right|^2
 =\E\int_0^1\|\sigma_u-C_n(u)\|_{\mathrm F}^2\dd u\longrightarrow0 .
\]
Differentiation of the singular measure $\tr\eta$ gives
$n\Delta\tr[N]\to0$ almost surely. Stopping on each cell when the
bracket trace has increased by $\alpha/n$ gives, for $\alpha,z>0$,
\[
 \mathbb P(\sqrt n|\Delta N|>z)
 \le\mathbb P(n\Delta\tr[N]\ge\alpha)+\alpha/z^2 .
\]
Letting $n\to\infty$ and then $\alpha\downarrow0$ shows that
$\sqrt n(\Delta X-C_n(t)\Delta W)\to0$ in probability.

\smalltitle{Conditional densities}
Write $g_n$ for the conditional density of $\varepsilon\sqrt n\,\Delta Z$
given $\mathcal G_n$. It is the density of the image of $\gamma_d$ by
the coordinatewise increasing map
\[
 z\longmapsto\varepsilon\sqrt n
 \big[F(s+1/n,B_s+z/\sqrt n)-F(s,B_s)\big].
\]
Almost surely these maps converge in $C^1$ on compact sets to
$z\mapsto\varepsilon D_t z$. The limiting map is invertible, so every
fixed point belongs eventually to the image and the inverse Jacobian
formula gives pointwise convergence of the densities. By Scheff\'e's
lemma and continuity of $D$, $\|g_n-g_s^0\|_1\to0$ almost surely, where
$g_u^0$ denotes the density of $N(0,\varepsilon^2D_uD_u^\top)$.
By \eqref{eq:noise-derivative}, at the image of $z$ the density $g_n$
is bounded by
\[
 C_{b,\varepsilon}\exp\!\left(2\sup_{u\le1}|B_u|_1
                     -|z|^2/2+2|z|_1\right),
 \qquad |z|_1=\sum_j|z_j|.
\]
Thus $g_n$ and all $g_u^0$ are bounded by a common random variable
$M_\varepsilon\ge1$ with $\E\log M_\varepsilon<\infty$.

Let $p_n$ be the conditional density of $\sqrt n\,\Delta Y$.
In the convolution defining $p_n$, replacing $g_n$ by $g_s^0$
costs at most $\|g_n-g_s^0\|_1$ in $L^1$. Replacing $\Delta X$ next
by $C_n(t)\Delta W$ costs at most
\[
 \E\!\left[\min\!\left\{2,\,
 \varepsilon^{-1}\|D_s^{-1}\|_{\rm op}
      \sqrt n\,|\Delta X-C_n(t)\Delta W|\right\}\,\middle|\,\mathcal G_n\right]
\]
by the $L^1$ bound for translates of a Gaussian density, obtained by
integrating its directional derivative. Both errors tend to zero in
mean since $D_s^{-1}\to D_t^{-1}$ almost surely. The resulting Gaussian
has covariance $(1-\varepsilon)^2 C_n(t)C_n(t)^\top+
\varepsilon^2D_sD_s^\top$, which tends to $A_t$ in probability.
Continuity of Gaussian densities in $L^1$ therefore gives
$\E\|p_n-p\|_1\to0$, where $p$ is the density of $N(0,A_t)$.

\smalltitle{Passage to entropy}
Both $p_n$ and $p$ are bounded by $M_\varepsilon$ by convolution.
Write $\mathsf s(p)=-\int p\log p$ for differential entropy.
Along a subsequence realising the lower limit, extract a further
subsequence converging almost everywhere in the product of probability
and Lebesgue measure. Applying Fatou's lemma to
$p_n\log(M_\varepsilon/p_n)$ gives
\[
 \liminf_n\E\mathsf s(p_n)\ge\E\mathsf s(p)
 =\tfrac d2\log(2\pi e)+\tfrac12\E\int_0^1\log\det A_u\dd u .
\]
The entropy chain rule and convexity allow conditioning on the larger
past $\mathcal G_n$ in the upper bound. Thus
\[
 \frac{H_n(Y)}{n}
 \le\E H(p_n\dd x\mid\gamma_d)
 =\tfrac d2\log(2\pi)+\tfrac12\E|\xi|^2-\E\mathsf s(p_n).
\]
Here $\E n|\Delta Y|^2=\E|\xi|^2$ by the martingale isometry,
including the contribution of the singular bracket. This proves
\eqref{eq:upper-grids}.
\end{proof}

\paragraph{Restoring the terminal law.}
Assume now $H(\mu\mid\gamma_d)<\infty$ and $P_1=\mu$.
The law $\mu$ has a density, so for large $R$ the matrix
$M_R=\int_{|u|\le R}uu^\top\mu(\dd u)$ is positive definite. Define
\[
 L(u)=M_R^{-1}\left(u\mathbf1_{\{|u|\le R\}}
                   -\int_{|v|\le R}v\,\mu(\dd v)\right).
\]
Then $L$ is bounded, $\int L\dd\mu=0$ and
$\int uL(u)^\top\mu(\dd u)=\Id$. Hence, for $|z|$ small enough,
\[
 K_z(\dd u)=(1+z\cdot L(u))\mu(\dd u)
\]
is a probability measure of mean $z$, with density between $1/2$ and
$3/2$ relative to $\mu$. Fix $b>0$ so that this holds for $|z|\le b\sqrt d$.
Given $(X_1,Z_1)$, draw an auxiliary variable $U$ from
$(1-\varepsilon)\delta_{X_1}+\varepsilon K_{Z_1}$.
Since $\E Z_1=0$, $U$ has law $\mu$, and
$\E[U\mid X_1,Z_1]=\xi$. Put $\nu=\Law(\xi)$ and
$\rho_y=\Law(U-y\mid\xi=y)$. These laws are centred for $\nu$-almost
every $y$, and
\begin{equation}\label{eq:repair-cost}
 m_*:=\E\int |v|^2\rho_\xi(\dd v)
 =\int |u|^2\mu(\dd u)-\E|\xi|^2,\qquad
 \E H(\rho_\xi\mid\gamma_d)<\infty .
\end{equation}

For the entropy assertion it is important to condition only on $\xi$.
The law of $Z_1$ has a bounded density by \eqref{eq:noise-derivative}
and Gaussian decay. Thus $\nu$ has a bounded density, and the joint law
of $(X_1,\xi)$ has bounded density relative to $\mu(\dd u)\dd y$.
The branch using $K_{Z_1}$ is dominated by $\tfrac32\mu\otimes\nu$.
Consequently $\Law(U,\xi)$ has bounded density relative to
$\mu(\dd u)\dd y$ and finite relative entropy with respect to
$\mu\otimes\gamma_d$, since $\E|\xi|^2<\infty$. In particular the
mutual information $I(U;\xi)=H(\Law(U,\xi)\mid\mu\otimes\nu)$
is finite. The chain rule and translation by the conditional mean give
\[
 \E H(\rho_\xi\mid\gamma_d)
 =H(\mu\mid\gamma_d)+I(U;\xi)-\tfrac12\E|\xi|^2 .
\]

\paragraph{Concatenation.}
For each $y$ outside a $\nu$-null set, let $V^y$ be a Bass martingale
with terminal law $\rho_y$, driven by a fresh Brownian motion.
To see joint measurability, choose a Borel version of the conditional
laws. The optimal plans from $\gamma_d$ to $\rho_y$ depend measurably
on $y$ by stability and uniqueness of quadratic optimal transport.
Indeed, along $W_2$ convergence of the targets, tightness and lower
semicontinuity of the cost make every limit point optimal for the
limiting target. Disintegrating the plans mixed against $\nu(\dd y)$
over $(y,z)$ with law $\nu\otimes\gamma_d$ gives point masses almost
everywhere. Their barycentres give a jointly measurable transport map.
Taking the conditional expectation of its value at the fresh Brownian
endpoint, with $\xi$ known at time zero, gives $V^\xi$ with a continuous
version by Brownian martingale representation.

For $\alpha=2^{-j}$, $j\ge1$, set $r=1-\alpha$ and define
\[
 X^{\varepsilon,\alpha}_t=
 \begin{cases}
 Y_{t/r}, &0\le t\le r,\\
 \xi+V^\xi_{(t-r)/\alpha}, &r<t\le1 .
 \end{cases}
\]
This is a continuous square-integrable martingale with terminal law
$\mu$. Write $P^{\varepsilon,\alpha}$ for its law. For a unit-time
martingale $V$ with $\E|V_1|^2=m$ run over an interval of length
$\ell$ containing $k=n\ell$ grid steps, the contribution to the
normalised grid entropy is
\begin{equation}\label{eq:block-cost}
 \ell\,\frac{H_k(V)}{k}+C(\ell,m),\qquad
 C(\ell,m)=\tfrac12\big[(1-\ell)m+\ell d\log\ell\big].
\end{equation}
Indeed, replacing the Brownian increment covariance $\Id/k$ by $\Id/n$
in the density ratio adds
$\tfrac12[(n-k)m+kd\log(k/n)]$ before division by $n$.
By \eqref{eq:action-terminal}, or directly by the change of rate
$a_s\mapsto a_s/\ell$, the action of this block is
$\ell J_I(V)+C(\ell,m)$, including any singular part.

For $n=2^m$ with $m\ge j$, the junction $r$ is sampled. Given the
first block, the law of the subsequent increments depends only on $\xi$,
so the entropy chain rule adds the contributions in \eqref{eq:block-cost}.
The last block has $2^{m-j}$ steps. By \eqref{eq:bass-grid} its unit-time
normalised entropy is bounded by $H(\rho_y\mid\gamma_d)$ and converges to
$J_I(V^y)$. The first block has $(2^j-1)2^{m-j}$ steps, which need not be a
power of two. Applying Lemma~\ref{lem:regularised-grids} to this block
and dominated convergence using \eqref{eq:repair-cost} to the last gives
\begin{align*}
 \limsup_{m\to\infty}2^{-m}H_{2^m}(X^{\varepsilon,\alpha})
 &\le rJ_I(Y)+\alpha\overline J
       + C(r,\E|\xi|^2)+ C(\alpha,m_*)\\
 &=J_I(P^{\varepsilon,\alpha}).
\end{align*}
Here $\overline J=\int J_I(V^y)\nu(\dd y)$. The action identity holds
for the concatenated law because the bracket is determined by the path. Lemma~\ref{lem:entropy}
gives the reverse bound for the lower limit, hence
$h(P^{\varepsilon,\alpha}\mid\W_d)=J_I(P^{\varepsilon,\alpha})$.

\paragraph{Limits.}
First let $j\to\infty$ at fixed $\varepsilon$, so $\alpha=2^{-j}\downarrow0$.
By \eqref{eq:repair-cost} and \eqref{eq:action-terminal},
\[
 \lim_{\alpha\downarrow0} J_I(P^{\varepsilon,\alpha})
 =J_I(Y)+\tfrac12m_*
 =\tfrac12\left(\int |u|^2\mu(\dd u)-d
                  -\E\int_0^1\log\det A_t\dd t\right).
\]
As $\varepsilon\downarrow0$, $A_t\to a_t$ and
$\log\det A_t\ge\log\det a_t+2d\log(1-\varepsilon)$.
The positive part is bounded by $\tr a_t+db^2$, so dominated convergence
gives $J_I(P)$ in the limit. Moreover $m_*\to0$ since $\xi\to X_1$
in $L^2$. On the first block,
\[
 \sup_{t\le r}|Y_{t/r}-X_t|
 \le\varepsilon(\|X\|_\infty+\|Z\|_\infty)
      +\sup_{|s-t|\le\alpha}|X_s-X_t| .
\]
The right side tends to zero in $L^2$ as both parameters go to zero
by continuity and Doob's inequality. On the
last block $\E\sup_{s\le1}|V^\xi_s|^2\le4m_*$, while
$\xi\to X_1$ in $L^2$ and
$\E\sup_{r\le t\le1}|X_t-X_1|^2\to0$ as $r\uparrow1$.
A diagonal sequence proves \eqref{eq:recovery} and the claimed
convergence in the uniform norm. Taking the infimum over $P$ gives
$\hmin(\mu)\le\Jmin(\mu)$. Lemma~\ref{lem:entropy} proves the reverse
inequality, completing the proof of Theorem~\ref{thm:values}.

\providecommand{\bysame}{\leavevmode\hbox to3em{\hrulefill}\thinspace}
\providecommand{\MR}{\relax\ifhmode\unskip\space\fi MR }
\providecommand{\MRhref}[2]{%
  \href{http://www.ams.org/mathscinet-getitem?mr=#1}{#2}
}
\providecommand{\href}[2]{#2}


\begin{thebibliography}{DVMTU21}

\bibitem[Bas83]{Bass}
Richard~F. Bass, \emph{Skorokhod imbedding via stochastic integrals},
  S{\'e}minaire de Probabilit{\'e}s {XVII}, Lecture Notes in Mathematics, vol.
  986, Springer, Berlin, 1983, pp.~221--224.

\bibitem[BKB24]{BackhoffBellotto}
Julio Backhoff and Edoardo Kimani~Bellotto, \emph{Multidimensional specific
  relative entropy between continuous martingales}, 2024.

\bibitem[Bre91]{Brenier1991}
Yann Brenier, \emph{Polar factorization and monotone rearrangement of
  vector-valued functions}, Communications on Pure and Applied Mathematics
  \textbf{44} (1991), no.~4, 375--417.

\bibitem[BVB24]{MostExciting}
Julio Backhoff-Veraguas and Mathias Beiglb{\"o}ck, \emph{The most exciting
  game}, Electronic Communications in Probability \textbf{29} (2024), 1--12,
  Paper no.~6.

\bibitem[BVBBE20]{BBBE}
Julio Backhoff-Veraguas, Daniel Bartl, Mathias Beiglb{\"o}ck, and Manu Eder,
  \emph{Adapted {Wasserstein} distances and stability in mathematical finance},
  Finance and Stochastics \textbf{24} (2020), no.~3, 601--632.

\bibitem[BVBST26]{BBST}
Julio Backhoff-Veraguas, Mathias Beiglb{\"o}ck, Walter Schachermayer, and
  Bertram Tschiderer, \emph{Existence of {Bass} martingales and the martingale
  {Benamou--Brenier} problem in {$\mathbb R^d$}}, Annals of Probability
  \textbf{54} (2026), no.~5, 2216--2263.

\bibitem[BVU23]{BackhoffUnterberger}
Julio Backhoff-Veraguas and Clara Unterberger, \emph{On the specific relative
  entropy between martingale diffusions on the line}, Electronic Communications
  in Probability \textbf{28} (2023), 1--12, Paper no.~37.

\bibitem[BVZ26]{BackhoffZhang}
Julio Backhoff-Veraguas and Xin Zhang, \emph{Specific {Wasserstein} divergence
  between continuous martingales}, Mathematics of Operations Research
  \textbf{51} (2026), no.~4, 3387--3415.

\bibitem[BWZ24]{BWZExciting}
Julio Backhoff, Zhizhang Wang, and Xin Zhang, \emph{Exciting games and
  {Monge--Amp\`ere} equations}, arXiv:2412.01995, 2024.

\bibitem[CEGNT25]{CGNT25}
Dario Cordero-Erausquin, Nathael Gozlan, Shohei Nakamura, and Hiroshi Tsuji,
  \emph{Duality and {Heat} flow}, Advances in Mathematics \textbf{467} (2025),
  Paper No.~110161.

\bibitem[CFM24]{CourtadeFathiMikulincer2024}
Thomas~A. Courtade, Max Fathi, and Dan Mikulincer, \emph{Stochastic proof of
  the sharp symmetrized {Talagrand} inequality}, Comptes Rendus
  Math{\'e}matique \textbf{362} (2024), 1779--1784.

\bibitem[CL26]{ContLim}
Rama Cont and Fang~Rui Lim, \emph{Causal transport on path space}, To appear in
  \emph{Annals of Probability}, 2026,
  \href{https://arxiv.org/abs/2412.02948}{arXiv:2412.02948}.

\bibitem[Con26]{ContBridges2026}
Rama Cont, \emph{Optimal martingale bridges: specific entropy and causal
  transport}, 2026,  Mathematical Institute, University of
  Oxford.

\bibitem[DKPS26]{DebKimPalSchiebinger}
Nabarun Deb, Young-Heon Kim, Soumik Pal, and Geoffrey Schiebinger,
  \emph{{Wasserstein} mirror gradient flow as the limit of the {Sinkhorn}
  algorithm}, Annals of Probability \textbf{54} (2026), no.~5, 2264--2309.

\bibitem[DS12]{DS12}
Panagiota Daskalopoulos and Ovidiu Savin, \emph{{$C^{1,\alpha}$} regularity of
  solutions to parabolic {M}onge--{A}mp\`ere equations}, Amer. J. Math.
  \textbf{134} (2012), no.~4, 1051--1087.

\bibitem[DVMTU21]{DeVecchiEtAl2021}
Francesco~C. De~Vecchi, Elisa Mastrogiacomo, Mattia Turra, and Stefania
  Ugolini, \emph{Noether theorem in stochastic optimal control problems via
  contact symmetries}, Mathematics \textbf{9} (2021), no.~9, 953.

\bibitem[DZ26]{DolinskyZhang}
Yan Dolinsky and Xin Zhang, \emph{Scaling limits for exponential hedging in the
  {Brownian} framework}, SIAM Journal on Control and Optimization \textbf{64}
  (2026), no.~2, 748--762.

\bibitem[Fat18]{Fathi2018}
Max Fathi, \emph{A sharp symmetrized form of {Talagrand}'s transport-entropy
  inequality for the {Gaussian} measure}, Electronic Communications in
  Probability \textbf{23} (2018), 1--9, Paper no.~81.

   \bibitem[F{\"o}l22a]{FoellmerDirichlet}
Hans F{\"o}llmer, \emph{Doob decomposition, {Dirichlet} processes, and
  entropies on {Wiener} space}, Dirichlet Forms and Related Topics, Springer, Singapore, 2022, pp.~119--141.
\bibitem[F{\"o}l22b]{FoellmerCouplings}
Hans F{\"o}llmer, \emph{Optimal couplings on {Wiener} space and an extension of
  {Talagrand}'s transport inequality}, Stochastic Analysis, Filtering, and
  Stochastic Optimization (George Yin and Thaleia Zariphopoulou, eds.),
  Springer, Cham, 2022, pp.~147--175.

\bibitem[Gan91]{GantertThesis}
Nina Gantert, \emph{Einige gro{\ss}e {Abweichungen} der {Brownschen Bewegung}},
  Ph.D. thesis, Friedrich-Wilhelms-Universit{\"a}t Bonn, 1991, Bonner
  Mathematische Schriften, no.~224.

\bibitem[Gan94]{Gantert1994}
\bysame, \emph{Self-similarity of {Brownian} motion and a large deviation
  principle for random fields on a binary tree}, Probability Theory and Related
  Fields \textbf{98} (1994), no.~1, 7--20.

\bibitem[GL10]{GL10}
Nathael Gozlan and Christian L{\'e}onard, \emph{Transport inequalities. {A}
  survey}, Markov Processes and Related Fields \textbf{16} (2010), no.~4,
  635--736. \MR{2895086}

\bibitem[HT19]{HuesmannTrevisan}
Martin Huesmann and Dario Trevisan, \emph{A {Benamou--Brenier} formulation of
  martingale optimal transport}, Bernoulli \textbf{25} (2019), no.~4A,
  2729--2757.

\bibitem[Kir25]{Kirchner2025}
Gregor Kirchner, \emph{Specific relative entropy and the {Gantert} conjecture},
  Master's thesis, Universit{\"a}t Wien, 2025,
  \href{https://utheses.univie.ac.at/detail/78897}{doi:10.25365/thesis.80670}.

\bibitem[Las18]{Lassalle}
R{\'e}mi Lassalle, \emph{Causal transport plans and their
  {Monge}--{Kantorovich} problems}, Stochastic Analysis and Applications
  \textbf{36} (2018), no.~3, 452--484.

\bibitem[Mau91]{Mau91}
Bernard Maurey, \emph{Some deviation inequalities}, Geometric and Functional
  Analysis \textbf{1} (1991), no.~2, 188--197.

\bibitem[McC97]{McCann1997}
Robert~J. McCann, \emph{A convexity principle for interacting gases}, Advances
  in Mathematics \textbf{128} (1997), no.~1, 153--179.

\bibitem[PI05]{PI05}
Roman~O. Popovych and Nataliya~M. Ivanova, \emph{Potential equivalence
  transformations for nonlinear diffusion--convection equations}, J. Phys. A:
  Math. Gen. \textbf{38} (2005), no.~14, 3145--3155.

\bibitem[PVI07]{PopovychVaneevaIvanova}
Roman~O. Popovych, Olena~O. Vaneeva, and Nataliya~M. Ivanova, \emph{Potential
  nonclassical symmetries and solutions of fast diffusion equation}, Physics
  Letters A \textbf{362} (2007), no.~2--3, 166--173.

\bibitem[SV79]{StroockVaradhan}
Daniel~W. Stroock and S.~R.~Srinivasa Varadhan, \emph{Multidimensional
  diffusion processes}, Grundlehren der mathematischen Wissenschaften, vol.
  233, Springer, Berlin, 1979.

\end{thebibliography}
\end{document}